\documentclass[10pt,a4paper]{amsart}

\usepackage{geometry} 
\usepackage{placeins} \newgeometry{tmargin=2.5cm, bmargin=3cm, lmargin=2.5cm, rmargin=2.5cm}
\usepackage[T1]{fontenc}
\usepackage{graphicx}
\usepackage{enumerate}
\usepackage{amsmath,amsfonts,amssymb}
\usepackage{mathtools}
\usepackage{ulem}
\usepackage{color}
\usepackage[authoryear,round]{natbib}
\definecolor{citation}{rgb}{0.2,0.58,0.2} 
\definecolor{formula}{rgb}{0.1,0.2,0.6}
\definecolor{url}{rgb}{0.3,0,0.5}
\usepackage{pgf,tikz}
\usepackage{mathrsfs}
\usepackage{fancyhdr}
\usepackage{dsfont}
\usepackage{esint}
\usepackage{hyperref}
\usepackage{todonotes}

\usepackage[centertags]{amsmath}
\usepackage{algorithm}
\usepackage{algpseudocode}
\usepackage{xfrac}
\usepackage{subcaption}
\usepackage{cleveref}
\usepackage{apptools}
\theoremstyle{plain}
\newtheorem{coro}{\bf Corollary}[section]
\newtheorem{theo}{Theorem}
\newtheorem{lem}[coro]{Lemma}
\newtheorem{prop}[coro]{Proposition}

\newtheorem{rem}[coro]{Remark}

\theoremstyle{definition}

\makeatletter
\def\namedlabel#1#2{\begingroup
    #2%
    \def\@currentlabel{#2}%
    \phantomsection\label{#1}\endgroup
}
\makeatother

\makeatletter
\newcommand{\settheoremtag}[1]{
  \let\oldthetheorem\thetheorem
  \renewcommand{\thetheorem}{#1}
  \g@addto@macro\endtheorem{
    \addtocounter{theorem}{-1}
    \global\let\thetheorem\oldthetheorem}
  }
\makeatother

\definecolor{darkgreen}{rgb}{0.00, 0.50, 0.00} 
\definecolor{airforceblue}{rgb}{0.36,0.54, 0.66}
\definecolor{navyblue}{rgb}{0,0, 0.5}

\newcommand{\nocontentsline}[3]{}
\newcommand{\tocless}[2]{\bgroup\let\addcontentsline=\nocontentsline#1{#2}\egroup}

\def\mean#1{\mathchoice%
          {\mathop{\kern 0.2em\vrule width 0.6em height 0.69678ex depth -0.58065ex
                  \kern -0.8em \intop}\nolimits_{\kern -0.4em#1}}%
          {\mathop{\kern 0.1em\vrule width 0.5em height 0.69678ex depth -0.60387ex
                  \kern -0.6em \intop}\nolimits_{#1}}%
          {\mathop{\kern 0.1em\vrule width 0.5em height 0.69678ex
              depth -0.60387ex
                  \kern -0.6em \intop}\nolimits_{#1}}%
          {\mathop{\kern 0.1em\vrule width 0.5em height 0.69678ex depth -0.60387ex
                  \kern -0.6em \intop}\nolimits_{#1}}}

\title[Stochastic Mollified Gradient Descent]{Stochastic Mollified Gradient Descent: Zeroth-Order Optimization of Borel Measurable Objectives}

\author{B{\l}a\.zej Miasojedow and Krzysztof Zakrzewski}

\address{B{\l}a\.zej Miasojedow and Krzysztof Zakrzewski\\
Center of Trustworthy AI for Life Sciences\\
International Research Agendas Programme\\
University of Warsaw
}

\newcommand\blfootnote[1]{%
  \begingroup
  \renewcommand\thefootnote{}\footnote{#1}%
  \addtocounter{footnote}{-1}%
  \endgroup
}

\begin{document}

\begin{abstract}
We introduce stochastic mollified gradient descent (SMGD),
a zeroth-order method combining compactly supported smoothing
with unbiased estimates of the mollified gradient.
For Borel measurable objectives under suitable boundedness
assumptions, we establish finite-time and almost-sure
stationarity results with explicit dependence on sampling
effort.
Under smoothness and the Polyak--{\L}ojasiewicz condition,
geometrically decreasing smoothing scales yield geometric
convergence with a constant step size and fixed batch size.
Numerical experiments illustrate the theoretical guidance
and practical performance of SMGD.
\end{abstract}\maketitle
\blfootnote{%
BM's work on this publication was carried out as part of the project
``Center of Trustworthy Artificial Intelligence for Life Sciences''
(TRAILS), implemented under the International Research Agendas
programme of the Foundation for Polish Science co-financed by
the European Union under the European Funds for Smart Economy
2021--2027 (FENG).

\par\smallskip
KZ acknowledges support from the National Science Centre,
Poland, under the OPUS grant No.~2024/55/B/ST6/01694.

}

\section{Introduction}
Statistical computation and machine learning often involve
objectives that are nonsmooth, discontinuous, or difficult
to differentiate.
Examples include empirical area-under-the-curve (AUC)
risk, which depends on pairwise comparisons of scores,
and criteria involving threshold events or discrete
decisions \citep{ermoliev1995mollifier,andrieu2024gradient,
andrieu2025convergence}.
Such objectives may have flat regions separated by jumps,
so local derivative information can be unavailable or
uninformative.
This motivates optimization methods that use function
values and remain applicable without continuity or
convexity assumptions.

We consider the unconstrained problem
\begin{equation}
\label{eq:intro-problem}
    f_*:=\inf_{x\in\mathbb R^d}f(x),
    \qquad f:\mathbb R^d\to\mathbb R,
\end{equation}
using only function evaluations.
The theoretical analysis assumes that these evaluations
are exact and covers two settings: Borel measurable
objectives under suitable boundedness assumptions
and smooth objectives satisfying the
Polyak--{\L}ojasiewicz (PL) condition.
We aim to construct a stochastic zeroth-order method
whose convergence guarantees explicitly account for
the finite sampling effort used at each iteration.

To this end, we introduce stochastic mollified gradient
descent (SMGD) for objectives $f:\mathbb R^d\to\mathbb R$.
The method uses paired function evaluations to estimate
the gradient of $F_\delta=f*\phi_\delta$, where $\phi_\delta$
is a probability density supported on the cube
$[-\delta/2,\delta/2]^d$ and $\delta>0$ is the smoothing
scale.
With step sizes $\gamma_k>0$ and smoothing scales
$\delta_k>0$, the iteration takes the form
\[
    X_{k+1}
    =
    X_k-\gamma_kG_{\delta_k,m,n}(X_k),
\]
where $G_{\delta_k,m,n}$ is an unbiased estimator of the
mollified gradient, obtained from $m$ independent replications
in each of $n$ randomly selected coordinate directions.
We quantify how the smoothing scale, step size,
batch size, and number of selected coordinates affect
convergence and computational cost.

The compact support of the kernel allows us to control
the estimator using bounds on $f$ near the current iterate.
For each coordinate, we normalize the positive and negative
parts of the kernel derivative into probability densities
and couple the corresponding samples by coordinate reflection.
The resulting representation of the mollified gradient
as an expectation of paired function differences yields
conditional moment bounds with explicit dependence on
the batch size and coordinate selection.
Under smoothness, these estimates involve squared gradient
norms and a term proportional to the squared smoothing
scale.
This variance structure is central to proving convergence
under the PL condition with a constant step size and
fixed sampling effort.

For Borel measurable objectives, we establish finite-time
bounds when $f$ is globally bounded, or when $f$ is bounded
on bounded sets and, for the prescribed horizon $N$, there exists a deterministic $R_N < \infty$, such that 
$\max_{0\leq k\leq N} \Vert X_k\Vert\leq R_N$ almost surely.
Writing $T_N=\sum_{k=0}^{N-1}\gamma_k$ and $\kappa=d/n$,
Theorem~\ref{theo:main_non-regular} gives
\begin{equation}
\label{eq:intro-finite-time}
    \frac1{T_N}\sum_{k=0}^{N-1}
        \gamma_k\mathbb E\|\nabla F_{\delta_k}(X_k)\|^2
    =
    \mathcal O\!\left(
        \frac{
            1+\dfrac{\kappa}{m}
            \sum_{k=0}^{N-1}\gamma_k^2/\delta_k^4
            +\log(\delta_0/\delta_N)
        }{T_N}
    \right)
\end{equation}
for nonincreasing smoothing scales and admissible step sizes.
This estimate shows how smoothing, Monte Carlo averaging,
and the optimization horizon interact.
Corollary~\ref{cor:smg-constant-parameters} yields an
$\mathcal O(\log^2(N+1)/\sqrt N)$ bound on the expected
squared mollified gradient norm at a randomly selected
iterate, using a smoothing scale and step size held constant
throughout the run and chosen for a prescribed horizon $N$.
Corollary~\ref{cor:smg-decreasing-parameters} provides the same
rate with a logarithmically decreasing smoothing scale
and step sizes proportional to $\delta_k^2/\sqrt{k+1}$.

With suitably coupled vanishing step sizes and smoothing
scales, Theorem~\ref{thm:smg-stationarity} also establishes
almost-sure convergence of the weighted average of squared
mollified gradient norms to zero.
This conclusion holds when $f$ is globally bounded or
when $f$ is bounded on bounded sets and the iterates are
almost surely bounded.
In the latter case, Corollary~\ref{cor:smg-mollifier-stationarity}
yields a subsequence converging to a point $X_\star$
satisfying $0\in\partial_\phi f(X_\star)$, where
$\partial_\phi f$ denotes the mollifier subdifferential
associated with the kernel family $(\phi_\delta)_{\delta>0}$,
following the construction of
\citet[Section~4]{ermoliev1995mollifier}.

These results complement the Gaussian-smoothing frameworks
of \citet{andrieu2024gradient,andrieu2025convergence}.
The earlier paper assumes exact integration, while the
later work also treats stochastic gradients.
However, the biased self-normalized importance-sampling
implementation of the model-based update remains outside
the latter analysis.
For discontinuous objectives, the stochastic remainder
in our descent estimate has the same dependence on the
step size and smoothing radius as the bound in
\citet[Lemma~2]{andrieu2025convergence}.
Our estimates additionally make the dependence on
Monte Carlo averaging and coordinate selection explicit.
Since the SMGD estimator is unbiased for every finite
batch size, the bounds apply directly to the implemented
algorithm with fixed $m$ and $n$.
Each update uses $2mn$ function evaluations, so the
iteration bounds translate into guarantees for a finite
evaluation budget $2mnN$.

Stronger guarantees for the last iterate hold for
$L$-smooth objectives satisfying the
Polyak--{\L}ojasiewicz (PL) condition with constant $\mu>0$.
Theorem~\ref{thm:pl-smooth-last-iterate} shows that an
admissible constant step size and fixed $m$ and $n$ suffice
for convergence of the expected objective gap and both
expected squared gradient norms whenever $\delta_k\to0$.
Neither convexity nor boundedness of the iterates is required.
Corollary~\ref{cor:pl-smooth-bandwidths} establishes
$\mathcal O(k^{-2q})$ convergence when
$\delta_k=\delta_0(k+1)^{-q}$, with $q>0$, and geometric
convergence for a suitably chosen geometrically decreasing
smoothing scale.
These rates apply to the expected objective gap and the
expected squared norms of both the true and mollified
gradients.
If $\sum_k\delta_k<\infty$,
Corollary~\ref{cor:pl-smooth-almost-sure} also ensures
almost-sure convergence of the iterates to a global minimizer.

These polynomial and geometric rates agree in order with
those established for zeroth-order methods based on random
orthogonal directions \citep{kozak2023zeroth}.
With a suitable geometric smoothing schedule, our bounds
imply a cost of
$\mathcal O((mdL/\mu)\log(1/\varepsilon))$
function evaluations to reach an expected objective gap
of at most $\varepsilon$, as $\varepsilon\downarrow0$
with the other parameters fixed.
These guarantees hold for the same estimator used in the
discontinuous setting, with explicit dependence on the
sampling parameters.

The two settings also suggest different smoothing schedules.
For Borel measurable objectives, the variance and smoothness
bounds deteriorate as the smoothing scale decreases,
favoring a gradual reduction of $\delta_k$ coupled with
decreasing step sizes.
Under smoothness and the PL condition, the smoothing bias
and the additive variance term vanish with $\delta_k$,
allowing geometric decay of the smoothing scale with a
constant step size.
Our experiments support this distinction:
among the tested schedules, gradual polynomial decay
performs best for the discontinuous objective, whereas
geometric decay gives the fastest reduction in the objective
gap for the smooth PL example
(Figure~\ref{fig:smg-bandwidth-schedules}).

We supplement the theoretical analysis with numerical
experiments on synthetic objectives, AUC optimization,
and reinforcement learning, using matched evaluation
or simulation budgets.
SMGD achieves better final performance than the selected
baselines on the discontinuous synthetic benchmark and
the reinforcement learning problem, while obtaining
somewhat lower AUC values than RQMC.
The experiments also illustrate the practical use of
SMGD with noisy function evaluations. The code used in the numerical experiments is available at
\url{https://github.com/miasojedow/Stochastic-Molified-Gradient-Descent.git}.

More broadly, stochastic optimization from function evaluations
has classical roots in the finite-difference method of
\citet{kiefer1952stochastic} and the simultaneous
perturbation method of \citet{spall1992multivariate}.
Randomized smoothing has been studied for nonsmooth
convex stochastic optimization
\citep{duchi2012randomized}, while gradient estimators
based on function values have been analyzed in bandit
optimization \citep{flaxman2005bandit}, convex optimization
\citep{duchi2015optimal,nesterov2017random}, and smooth
nonconvex stochastic optimization
\citep{ghadimi2013stochastic}.

In the discontinuous setting,
\citet{gupal1977discontinuous} studied stochastic
optimization of successively smoothed functions.
Mollifier subgradients and their connection with
minimization were developed by
\citet{ermoliev1995mollifier} and extended to stochastic
systems by \citet{ermoliev1997nonsmooth}.
More recently, \citet{andrieu2024gradient} developed
integration-based methods for irregular objectives, and
\citet{andrieu2025convergence} analyzed a class of
gradient-free schemes that also accommodates noisy
function evaluations.
Smoothing kernels based on Beta distributions were
already considered by \citet{kreimer1992nondifferentiable}.
At the estimator level, representing a kernel derivative
through its positive and negative parts is related to
weak, or measure-valued, differentiation
\citep{pflug1989sampling}.
Our coordinate-reflection construction provides an explicit
coupling of the corresponding sampling laws.

More recent zeroth-order methods provide finite-time
guarantees for Goldstein stationarity of Lipschitz,
nonsmooth, nonconvex objectives
\citep{lin2022gradientfree,kornowski2024optimal}.
A structured approach is developed by
\citet{rando2023optimal}, who use central finite differences
along random orthogonal directions to construct an
unbiased estimator of the gradient of a uniformly
smoothed objective.
Their analysis provides bounds on the smoothed gradient
and corresponding Goldstein-stationarity guarantees
under Lipschitz continuity.
These stationarity guarantees concern a different
criterion from the mollifier stationarity used in our
analysis of discontinuous objectives.  Our convergence arguments also draw on techniques from
biased stochastic approximation
\citep{karimi2019biased} and biased-gradient analysis
under the PL condition \citep{ajalloeian2020biased}.

The paper is organized as follows.
Section~2 introduces the smoothing construction and the
SMGD algorithm and relates minimization of the mollified
objective to the original problem.
Section~3 establishes finite-time bounds and almost-sure
stationarity results for Borel measurable objectives.
Section~4 develops last-iterate convergence guarantees
under smoothness and the PL condition.
Section~5 presents the numerical experiments.

\section{Stochastic mollified-gradient algorithm}
\label{sec:stochastic-algorithm}

In this section, we introduce stochastic mollified gradient
descent (SMGD), a derivative-free method based on random finite
differences that yield an exactly unbiased estimator of the
gradient of a mollified objective. We use a compactly supported
product kernel, which ensures that all function evaluations
remain within a neighbourhood of the current iterate determined
by the smoothing scale.

We first specify the smoothing kernel and the corresponding
mollified objective. Let \(f:\mathbb R^d\to\mathbb R\) be locally
integrable. For a smoothing scale \(\delta>0\), define
\(
    \beta_\delta(t)
    :=
    \frac{6}{\delta}
    \left(
        \frac14-\frac{t^2}{\delta^2}
    \right)
    \mathbf 1_{[-\delta/2,\delta/2]}(t).
\)
This is the density of the random variable
\(
    \delta\left(B-\frac12\right),
 \ 
    B\sim\operatorname{Beta}(2,2).
\)
The associated \(d\)-dimensional product kernel is
\begin{equation}
\label{eq:kernel}
    \phi_\delta(y)
    :=
    \prod_{i=1}^d\beta_\delta(y_i)
    =
    \prod_{i=1}^d
    \frac{6}{\delta}
    \left(
        \frac14-\frac{y_i^2}{\delta^2}
    \right)
    \mathbf 1_{[-\delta/2,\delta/2]}(y_i).
\end{equation}
We define the mollified objective by
\begin{equation}
\label{eq:F_delta}
    F_\delta(x)
    :=
    (f*\phi_\delta)(x)
    =
    \int_{\mathbb R^d}
        f(x-y)\phi_\delta(y)\,dy.
\end{equation}
Since \(\phi_\delta\) is supported on
\([-\delta/2,\delta/2]^d\), the value \(F_\delta(x)\)
depends only on the values of \(f\) in
\(   x+[-\delta/2,\delta/2]^d
\).

We choose the Beta\((2,2)\) kernel primarily for its computational
convenience. The one-dimensional kernel is symmetric, compactly
supported, and polynomial in the interior of its support.
It also vanishes at the endpoints \(\pm\delta/2\), which allows
differentiation of the convolution without boundary terms.
Moreover, the positive and negative parts of each coordinate
derivative of \(\phi_\delta\) admit simple factorizations.
After normalization, they define probability densities from
which samples can be drawn explicitly. These densities form
the basis of the gradient estimator introduced below.

The product structure simplifies the construction of the
coordinate-wise estimator. The same smoothing principle extends
to other sufficiently regular compactly supported kernels,
with corresponding changes to the sampling distributions
and normalization constants.

We next relate minimization of the mollified objective \(F_\delta\)
to the original problem. Following \citet{ermoliev1995mollifier},
we establish this connection under the additional assumption
of strong lower semicontinuity.

Recall that \(f:\mathbb R^d\to\mathbb R\) is
strongly lower semicontinuous if it is lower
semicontinuous and, for every \(x\in\mathbb R^d\), there exists
a sequence \(x_r\to x\) such that \(f\) is continuous at each
\(x_r\) and
\[
    f(x_r)\longrightarrow f(x).
\]
The following proposition makes this connection precise.
\begin{prop}
\label{prop:smg-minimization-consistency}
Suppose that $f:\mathbb R^d\to\mathbb R$ is locally integrable
and strongly lower semicontinuous. Then, for every sequence
$\delta_k\downarrow0$,
\[
    F_{\delta_k}
    \mathop{\longrightarrow}^{\mathrm{epi}}
    f.
\]
Suppose additionally that
\[
    \ell
    :=\liminf_{\|x\|\to\infty}f(x)
    >
    \inf_{x\in\mathbb R^d}f(x)
    =:m.
\]
Then $m$ is finite and $\operatorname*{argmin}f$ is nonempty
and compact. For all sufficiently large $k$, the sets
$\operatorname*{argmin}F_{\delta_k}$ are also nonempty and
compact, and are contained in a common compact set.

Moreover, every sequence
\[
    x_k\in
    \operatorname*{argmin}_{x\in\mathbb R^d}F_{\delta_k}(x),
\]
defined for all sufficiently large $k$, is bounded and satisfies
\[
    F_{\delta_k}(x_k)\longrightarrow m,
    \qquad
    \operatorname{dist}\!\left(
        x_k,\operatorname*{argmin}_{x\in\mathbb R^d}f(x)
    \right)\longrightarrow0.
\]
In particular, if $f$ has a unique global minimizer
$x^\star$, then $x_k\to x^\star$.
\end{prop}

\begin{proof}
Epi-convergence follows from
\citet[Theorem~3.7]{ermoliev1995mollifier}.
Choose $\alpha,\beta$ such that $m<\alpha<\beta<\ell$.
By the definition of $\ell$, there exists $R>0$ such that
$f(z)\geq\beta$ whenever $\|z\|\geq R$.
Hence the sublevel set
$\{x\in\mathbb R^d:f(x)\leq\alpha\}$
is nonempty, closed, and bounded.
By lower semicontinuity, $f$ attains a finite minimum on this
compact set. This minimum is global because $f>\alpha$
outside the set. Thus $m$ is finite and
$\operatorname*{argmin}f$ is nonempty and compact.

Fix $x^\star\in\operatorname*{argmin}f$.
By the recovery-sequence property of epi-convergence, there
exists a sequence $z_k\to x^\star$ such that
\[
    F_{\delta_k}(z_k)\longrightarrow f(x^\star)=m.
\]
In particular, $F_{\delta_k}(z_k)<\alpha$ for all sufficiently
large $k$.

On the other hand, since
$\operatorname{supp}\phi_{\delta_k}
\subseteq[-\delta_k/2,\delta_k/2]^d$
and $\delta_k\to0$, we have
$\|y\|\leq\sqrt d\,\delta_k/2\leq1$
for every $y\in\operatorname{supp}\phi_{\delta_k}$
and all sufficiently large $k$.
For such $k$, if $\|x\|\geq R+1$, then
$\|x-y\|\geq\|x\|-\|y\|\geq R$
throughout the support of $\phi_{\delta_k}$.
Thus $f(x-y)\geq\beta$ for every
$y\in\operatorname{supp}\phi_{\delta_k}$, and integration
against the probability density $\phi_{\delta_k}$ yields
\[
    F_{\delta_k}(x)
    =
    \int_{\mathbb R^d}
        f(x-y)\phi_{\delta_k}(y)\,dy
    \geq\beta.
\]
The continuity of $F_{\delta_k}$, together with
$F_{\delta_k}(z_k)<\alpha<\beta$ and the preceding bound,
shows that, for all sufficiently large $k$,
$F_{\delta_k}$ attains its global minimum on
$\overline B(0,R+1)$.

Integrating $f\geq m$ against the probability density
$\phi_{\delta_k}$ also gives $F_{\delta_k}(x)\geq m$
for every $x\in\mathbb R^d$.
Consequently, for any choice of minimizers
$x_k\in\operatorname*{argmin}F_{\delta_k}$,
\[
    m
    \leq F_{\delta_k}(x_k)
    \leq F_{\delta_k}(z_k)
    \longrightarrow m,
\]
which proves convergence of the minimum values.

Moreover, $x_k\in\overline B(0,R+1)$ for all sufficiently
large $k$, so the sequence $(x_k)$ is bounded.
For any convergent subsequence $x_{k_r}\to x$, the lower-bound
property of epi-convergence gives
\[
    f(x)
    \leq
    \liminf_{r\to\infty}
        F_{\delta_{k_r}}(x_{k_r})
    =m.
\]
Combining this with $f\geq m$, we obtain $f(x)=m$.
Thus every accumulation point of $(x_k)$ is a global
minimizer of $f$.

It follows that
\[
    \operatorname{dist}\!\left(
        x_k,\operatorname*{argmin}f
    \right)\longrightarrow0.
\]
If these distances did not tend to zero, compactness of
$\overline B(0,R+1)$ would give an accumulation point of
$(x_k)$ outside $\operatorname*{argmin}f$, contradicting
the preceding conclusion.

Finally, if $\operatorname*{argmin}f=\{x^\star\}$,
the convergence of the distances gives
$\|x_k-x^\star\|\to0$.
\end{proof}

Mollification also gives a differentiable objective, even when
$f$ is discontinuous or nondifferentiable.
We use this property to construct a gradient estimator based
only on function values. In particular, the derivatives of
$F_\delta$ can be computed by differentiating the kernel:
\[
    \frac{\partial F_\delta}{\partial x_j}(x)
    =
    \int_{\mathbb R^d}
        f(x-y)
        \frac{\partial\phi_\delta}{\partial y_j}(y)\,dy.
\]
For almost every $y\in\mathbb R^d$,
\begin{equation}
\label{eq:derivF}
    \frac{\partial\phi_\delta}{\partial y_j}(y)
    =
    -\frac{12y_j}{\delta^3}
    \prod_{i\neq j}
    \frac{6}{\delta}
    \left(
        \frac14-\frac{y_i^2}{\delta^2}
    \right)
    \mathbf 1_{[-\delta/2,\delta/2]^d}(y).
\end{equation}
Thus the derivative is nonpositive when
$y_j\in[0,\delta/2]$ and nonnegative when
$y_j\in[-\delta/2,0]$.

Each factor corresponding to $i\neq j$ integrates to one,
so integration over the half of the support with $y_j\geq0$
gives
\[
\begin{aligned}
    &\int_{\{0\leq y_j\leq\delta/2\}}
        \frac{\partial\phi_\delta}{\partial y_j}(y)\,dy=
    \left(
        \int_0^{\delta/2}
            -\frac{12y_j}{\delta^3}\,dy_j
    \right)
    \prod_{i\neq j}
    \left(
        \int_{-\delta/2}^{\delta/2}
            \frac{6}{\delta}
            \left(
                \frac14-\frac{y_i^2}{\delta^2}
            \right)\,dy_i
    \right)=-\frac{3}{2\delta}.
\end{aligned}
\]
By symmetry, the integral over the other half of the support is also
\begin{equation}
\label{eq:mas_partial}
    \int_{\{-\delta/2\leq y_j\leq0\}}
        \frac{\partial\phi_\delta}{\partial y_j}(y)\,dy
    =
    \frac{3}{2\delta}.
\end{equation}
To construct the sampling density, define the two half-cubes
\[
\begin{aligned}
    A_{\delta,j}^{+}
    &:=
    \left\{
        y\in[-\delta/2,\delta/2]^d:y_j\leq0
    \right\},\\
    A_{\delta,j}^{-}
    &:=
    \left\{
        y\in[-\delta/2,\delta/2]^d:y_j\geq0
    \right\}.
\end{aligned}
\]
The superscripts indicate the sign of
$\partial\phi_\delta/\partial y_j$, which is nonnegative
on $A_{\delta,j}^{+}$ and nonpositive on $A_{\delta,j}^{-}$.
By \eqref{eq:mas_partial}, for each $j=1,\ldots,d$, the function
\[
\begin{aligned}
    g_{\delta,j}(y)
    &:=
    \frac{2\delta}{3}
    \frac{\partial\phi_\delta}{\partial y_j}(y)
    \mathbf 1_{A_{\delta,j}^{+}}(y)=
    -\frac{8y_j}{\delta^2}
    \prod_{i\neq j}
    \frac{6}{\delta}
    \left(
        \frac14-\frac{y_i^2}{\delta^2}
    \right)
    \mathbf 1_{A_{\delta,j}^{+}}(y)
\end{aligned}
\]
is a probability density supported on $A_{\delta,j}^{+}$.
By symmetry, the corresponding probability density on
$A_{\delta,j}^{-}$ is $y\mapsto g_{\delta,j}(-y)$.
We can therefore express the derivative in terms of these densities as
\[
\begin{aligned}
    \frac{\partial F_\delta}{\partial x_j}(x)
    &=
    \frac{3}{2\delta}
    \int_{A_{\delta,j}^{+}}
        f(x-y)g_{\delta,j}(y)\,dy-
    \frac{3}{2\delta}
    \int_{A_{\delta,j}^{-}}
        f(x-y)g_{\delta,j}(-y)\,dy.
\end{aligned}
\]
Let $e_j$ be the $j$-th standard basis vector and define the
coordinate reflection $\mathcal R_jy:=y-2y_je_j$.
The derivative $\partial\phi_\delta/\partial y_j$ is odd
in the $j$-th coordinate, and
$\mathcal R_jA_{\delta,j}^{-}=A_{\delta,j}^{+}$.
Changing variables $y\mapsto\mathcal R_jy$ in the integral
over $A_{\delta,j}^{-}$ therefore gives
\begin{equation}
\label{eq:dif_gdelta}
\begin{aligned}
    \frac{\partial F_\delta}{\partial x_j}(x)
    &=
    \frac{3}{2\delta}
    \int_{A_{\delta,j}^{+}}
        \bigl(f(x-y)-f(x-\mathcal R_jy)\bigr)
        g_{\delta,j}(y)\,dy.
\end{aligned}
\end{equation}
The two evaluation points differ only in their $j$-th coordinate.
Consequently, any additive term in $f$ that is independent
of this coordinate cancels in the difference. This cancellation simplifies the variance estimates derived below.

To obtain a stochastic estimator from \eqref{eq:dif_gdelta},
let $Y_{\delta,j}$ be a random vector with density
$g_{\delta,j}$ on $A_{\delta,j}^{+}$.
The product structure of this density gives independent
coordinates that can be sampled explicitly.
Take mutually independent random variables
$B_i\sim\operatorname{Beta}(2,2)$ for $i\neq j$ and
$U\sim\mathcal U[0,1]$, and set
\begin{equation}
    Y_{\delta,j}^{i}
    =\delta\left(B_i-\frac12\right),
    \qquad i\neq j,
    \qquad
    Y_{\delta,j}^{j}
    =-\frac{\delta}{2}\sqrt U. \label{eq:y_coord_distribution}
\end{equation} 
The $j$-th coordinate takes values in $[-\delta/2,0]$
and has density
$\rho_\delta(y)=-(8y/\delta^2)\mathbf 1_{[-\delta/2,0]}(y)$.
Together with the Beta densities of the remaining coordinates,
this gives the joint density $g_{\delta,j}$.

With this choice, \eqref{eq:dif_gdelta} becomes
\begin{equation}
\label{eq:difF-E}
    \frac{\partial F_\delta}{\partial x_j}(x)
    =
    \frac{3}{2\delta}
    \mathbb E\!\left[
        f(x-Y_{\delta,j})
        -
        f(x-\mathcal R_jY_{\delta,j})
    \right].
\end{equation}
This expresses $\partial_jF_\delta(x)$ as the expectation
of a scaled random finite difference in the $j$-th coordinate,
with identical random offsets in the remaining coordinates.
Replacing the expectation in \eqref{eq:difF-E} by a Monte Carlo
average yields an unbiased estimator of $\partial_jF_\delta(x)$.

We now combine the coordinatewise Monte Carlo approximation
with random coordinate selection to estimate the full gradient.
Fix a batch size $m\geq1$ and an integer $1\leq n\leq d$.
For each $j=1,\ldots,d$, let
$Y_{\delta,j}^{(1)},\ldots,Y_{\delta,j}^{(m)}$
be independent copies of $Y_{\delta,j}$.
Let $J$ be a uniformly distributed subset of $\{1,\ldots,d\}$
of cardinality $n$, independent of the coordinate samples,
and put $\kappa:=d/n$.
We define
\begin{equation}
\label{eq:defG-subset}
    G_{\delta,m,n}(x;J)
    :=
    \frac{3\kappa}{2m\delta}
    \sum_{j\in J}\sum_{r=1}^{m}
    \left[
        f\!\left(x-Y_{\delta,j}^{(r)}\right)
        -
        f\!\left(x-\mathcal R_jY_{\delta,j}^{(r)}\right)
    \right]e_j.
\end{equation}
Only the samples corresponding to $j\in J$ need to be generated
and evaluated, so computing $G_{\delta,m,n}(x;J)$ requires
$2mn$ function evaluations.

The factor $\kappa$ compensates for selecting each coordinate
with probability $\mathbb P(j\in J)=n/d=1/\kappa$.
Indeed, independence of $J$ and the coordinate samples,
together with \eqref{eq:difF-E}, gives
\[
\begin{aligned}
    \mathbb E[G_{\delta,m,n}(x;J)]
    &=
    \kappa\sum_{j=1}^{d}
        \mathbb P(j\in J)\,
        \partial_jF_\delta(x)e_j=\nabla F_\delta(x).
\end{aligned}
\]
Thus $G_{\delta,m,n}(x;J)$ is an unbiased estimator of
$\nabla F_\delta(x)$.
The choices $n=1$ and $n=d$ give an estimator using a single
randomly selected coordinate and one using all coordinates,
respectively.

Unbiasedness holds for every fixed $m$ and $n$, including $m=1$.
Increasing $m$ reduces the Monte Carlo contribution to the
variance whenever it is finite.
The smoothing parameter $\delta$ changes the objective itself:
larger values average $f$ over wider neighbourhoods, while
$\delta\downarrow0$ makes the smoothing increasingly local.

We now use this estimator to define stochastic mollified gradient
descent (SMGD). Let $(\delta_k)_{k\geq0}$ and
$(\gamma_k)_{k\geq0}$ be deterministic sequences of positive
smoothing scales and step sizes, respectively.
At each iteration $k$, the subset $J_k$ and the coordinate
samples are drawn, independently of the past, according
to the sampling scheme above. The SMGD iteration is
\begin{equation}
\label{eq:smg-iteration}
    X_{k+1}
    =
    X_k-\gamma_kG_{\delta_k,m,n}(X_k;J_k).
\end{equation}

The next section establishes stationarity and finite-time
estimates for Borel measurable objectives under suitable
boundedness assumptions.
We then consider $L$-smooth objectives satisfying the
Polyak--{\L}ojasiewicz condition and derive estimates for
the last iterate, together with almost-sure convergence
results under additional conditions on the smoothing scales.


\section{Convergence for Borel Measurable Objectives}
In this section, we study the convergence of SMGD for
Borel measurable objectives. We assume either that $f$ is
globally bounded or that $f$ is bounded on bounded sets and
the iterates satisfy suitable boundedness conditions.
The analysis uses the compact support of the mollifier
and the sampling construction of the gradient estimator.

Compact support allows us to control the mollified objective
using bounds on $f$ in a neighbourhood of the iterates.
The estimator uses the normalized positive and negative
parts of each coordinate derivative of the mollifier as
sampling densities, yielding unbiased estimates with
conditional variances controlled by the same bounds.

To describe the sampling scheme, let
$(\mathcal F_k)_{k\geq0}$ denote the filtration containing
the history before the samples at iteration $k$ are drawn.
At each iteration, we draw a uniform subset
$J_k\subseteq\{1,\ldots,d\}$ of cardinality $n$ and
coordinate samples with the laws specified in the
construction of the estimator. The coordinate samples
are independent of $J_k$, and the joint collection of
$J_k$ and these samples is independent of $\mathcal F_k$.

We begin with two technical lemmas providing local estimates
for the mollified objective and conditional moment bounds
for the stochastic gradient estimator.
\begin{lem}\
\label{lem:smg-local-estimates}
Suppose that $f:\mathbb R^d\to\mathbb R$ is Borel measurable
and bounded on bounded sets.
Fix $R>0$ and $\delta_0>0$, and let $M_R>0$ satisfy
\[
    |f(y)|\leq M_R
    \qquad\text{whenever }
    \|y\|\leq R+\sqrt d\,\delta_0/2.
\]

Then for every $0<\delta\leq\delta_0$ and
$\|x\|,\|z\|\leq R$,
\begin{align}
    |F_\delta(x)|
    &\leq M_R,
    \label{eq:smg-value-bound}\\
    \|\nabla F_\delta(x)\|
    &\leq\frac{3\sqrt d\,M_R}{\delta},
    \label{eq:smg-gradient-bound}\\
    \|\nabla F_\delta(x)-\nabla F_\delta(z)\|
    &\leq
    \frac{(9d+15)M_R}{\delta^2}\|x-z\|.
    \label{eq:smg-lipschitz-bound}
\end{align}
Moreover, for every $0<\varepsilon\leq\delta\leq\delta_0$
and $\|x\|\leq R$,
\begin{equation}
\label{eq:smg-scale-bound}
    |F_\varepsilon(x)-F_\delta(x)|
    \leq
    \frac{2dM_R}{\sqrt3}
    \log\frac{\delta}{\varepsilon}.
\end{equation}
\end{lem}

\begin{proof}
For $\|x\|\leq R$ and $\delta\leq\delta_0$, the convolution
at $x$ uses only values of $f$ in
$\overline B(0,R+\sqrt d\,\delta_0/2)$.
Since $\phi_\delta$ is a probability density,
\eqref{eq:smg-value-bound} follows. Moreover,
$\|\partial_j\phi_\delta\|_{L^1}
=\|\beta_\delta'\|_{L^1}=3/\delta$, so
\[
    |\partial_j F_\delta(x)|\leq \frac{3M_R}{\delta}.
\]
Summing the squared coordinate bounds proves
\eqref{eq:smg-gradient-bound}.

To prove \eqref{eq:smg-lipschitz-bound}, observe that
$\beta_\delta'$ is linear on $(-\delta/2,\delta/2)$,
with slope $-12/\delta^3$, and has a jump of magnitude
$6/\delta^2$ at each endpoint. Its total variation is
therefore $24/\delta^2$. Consequently, for $h\in\mathbb R$,
\[
    \|\beta_\delta'(\cdot+h)-\beta_\delta'\|_{L^1}
        \leq \frac{24}{\delta^2}|h|,
    \qquad
    \|\beta_\delta(\cdot+h)-\beta_\delta\|_{L^1}
        \leq \frac3\delta |h|.
\]
Indeed, the $L^1$ norm of a translation difference is at
most the translation length times the total variation.
In the product defining $\partial_j\phi_\delta$, translate
one coordinate at a time and apply these inequalities. For
$h=x-z$ this gives
\[
\begin{aligned}
 |\partial_j F_\delta(x)-\partial_j F_\delta(z)|
 &\leq M_R
    \|\partial_j\phi_\delta(\cdot+h)-\partial_j\phi_\delta\|_{L^1}\\
 &\leq \frac{M_R}{\delta^2}
    \left(24|h_j|+9\sum_{i\ne j}|h_i|\right)
    = \frac{M_R}{\delta^2}
    \left(15|h_j|+9\sum_{i}|h_i|\right).
\end{aligned}
\]
Here the factor $9/\delta^2$ is the product of
$\|\beta_\delta'\|_{L^1}$ and $3/\delta$.Using $\|h\|_1\leq\sqrt d\,\|h\|$ proves
\eqref{eq:smg-lipschitz-bound}.

Finally, differentiation of $\beta_\delta$ with respect
to $\delta$ gives
\[
    \left\|\frac{\partial\beta_\delta}{\partial\delta}
    \right\|_{L^1}
    =\frac{6}{\delta}\int_{-1/2}^{1/2}
             \left|3t^2-\frac14\right|\,dt
    =\frac{2}{\sqrt3\,\delta}.
\]
Here the endpoints contribute no boundary term because
$\beta_\delta$ vanishes there. The product rule and
normalization of $\beta_\delta$ give
\[
    \|\partial_\delta\phi_\delta\|_{L^1}
    \leq d\|\partial_\delta\beta_\delta\|_{L^1}
    =\frac{2d}{\sqrt3\,\delta}.
\]
Hence
\[
    |F_\varepsilon(x)-F_\delta(x)|
    \leq M_R\|\phi_\varepsilon-\phi_\delta\|_{L^1}
    \leq M_R\int_\varepsilon^\delta\frac{2d}{\sqrt3\,s}\,ds
    =\frac{2dM_R}{\sqrt3}\log\frac{\delta}{\varepsilon},
\]
as claimed.
\end{proof}

\begin{lem}
\label{lem:smg-noise-estimates}
Suppose that $f:\mathbb R^d\to\mathbb R$ is Borel measurable
and consider the SMGD iteration
\[
    X_{k+1}
    =X_k-\gamma_kG_{\delta_k,m,n}(X_k;J_k),
\]
with fixed $m\geq 1$ and $1\leq n \leq d$.
Fix $N\geq 1$, let the parameters be deterministic and satisfy
\[
    \gamma_k>0,
    \qquad
    0<\delta_{k+1}\leq\delta_k,
    \qquad k=0,\ldots,N-1,
\]
and put $\kappa:=d/n$.

Let $\mathcal F_k$ contain the history before the samples
at iteration $k$ are drawn, so that $X_k$ is
$\mathcal F_k$-measurable.
At each iteration, $J_k$ is a uniform subset of
$\{1,\ldots,d\}$ of cardinality $n$, independent of the
coordinate samples. The joint collection of $J_k$ and the
coordinate samples is independent of $\mathcal F_k$, and
the replicates within each coordinate batch are independent.

Assume that one of the following conditions holds:
\begin{enumerate}
    \item[(i)] There exists $M>0$ such that
    \[
        |f(x)|\leq M
        \qquad\text{for every }x\in\mathbb R^d.
    \]

    \item[(ii)] The function $f$ is bounded on bounded sets,
    and there exists a deterministic $R>0$ such that
    \[
        \mathbb P\!\left(
            \max_{0\leq k\leq N}\|X_k\|\leq R
        \right)=1.
    \]
    In this case, set
    \[
        M:=1+\sup_{\|y\|\leq R+\sqrt d\,\delta_0/2}|f(y)|.
    \]
\end{enumerate}

Define
\[
    \xi_k
    :=G_{\delta_k,m,n}(X_k;J_k)
      -\nabla F_{\delta_k}(X_k).
\]
Then, for every $k=0,\ldots,N-1$, almost surely,
\[
    \mathbb E[\xi_k\mid\mathcal F_k]=0
\]
and
\begin{equation}
\label{eq:smg-variance-bound}
\begin{aligned}
    \mathbb E[\|\xi_k\|^2\mid\mathcal F_k]
    &\leq
    (\kappa-1)\|\nabla F_{\delta_k}(X_k)\|^2
    +\frac{9d\kappa M^2}{m\delta_k^2}.
\end{aligned}
\end{equation}
\end{lem}

\begin{proof}
For fixed $x$ and $\delta$, denote a single coordinate
estimate by
\[
    D_{\delta,j}(x)
    :=
    \frac{3}{2\delta}
    \bigl[f(x-Y_{\delta,j})-f(x-\mathcal R_jY_{\delta,j})\bigr].
\]
By \eqref{eq:difF-E}, $\mathbb E D_{\delta,j}(x)
=\partial_jF_\delta(x)$. Let $\overline D_{\delta,j}(x)$
be the mean of the $m$ samples. The $j$-th coordinate of
$G_{\delta,m,n}(x;J)$ is
$\kappa\mathbf 1_{\{j\in J\}}\overline D_{\delta,j}(x)$.
Since $\mathbb P(j\in J)=1/\kappa$ and $J$ is independent
of the samples, this coordinate also has mean
$\partial_jF_\delta(x)$. Independence of the samples within each batch gives
\[
    \mathbb E\bigl|G_{\delta,m,n}^{j}(x;J)\bigr|^2
    =
    \kappa\left(
       |\partial_jF_\delta(x)|^2
       +\frac1m\operatorname{Var}(D_{\delta,j}(x))
    \right).
\]
Summing over $j$ and subtracting the squared norm of the
mean yields
\begin{equation}
        \mathbb E\|G_{\delta,m,n}(x;J)-\nabla F_\delta(x)\|^2
    =
    (\kappa-1)\|\nabla F_\delta(x)\|^2
    +\frac{\kappa}{m}\sum_{j=1}^d
        \operatorname{Var}(D_{\delta,j}(x)). \label{eq:variance_equality}
\end{equation}

Conditionally on $\mathcal F_k$, these identities apply at
$x=X_k$ and $\delta=\delta_k$, since the samples at
iteration $k$ are independent of $\mathcal F_k$. Under
either boundedness assumption, each of the two function
values in $D_{\delta_k,j}(X_k)$ is bounded in absolute
value by $M$. Thus $|D_{\delta_k,j}(X_k)|\leq3M/\delta_k$
almost surely. Conditional unbiasedness gives
$\mathbb E[\xi_k\mid\mathcal F_k]=0$, and the variance
identity gives \eqref{eq:smg-variance-bound}.
\end{proof}

We now use these estimates to establish an almost sure
stationarity result for SMGD. The following theorem gives
conditions on the step sizes and smoothing scales under
which the weighted average of the squared mollified
gradient norms converges to zero almost surely.
\begin{theo}
\label{thm:smg-stationarity}
Suppose that $f:\mathbb R^d\to\mathbb R$ is Borel measurable
and consider the SMGD iteration \eqref{eq:smg-iteration},
with fixed $m\geq1$, $1\leq n\leq d$, and the sampling assumptions
of Lemma~\ref{lem:smg-noise-estimates}.

Assume that one of the following conditions holds:
\begin{enumerate}
    \item[(i)] There exists $M>0$ such that
    \[
        |f(x)|\leq M
        \qquad\text{for every }x\in\mathbb R^d.
    \]

    \item[(ii)] The function $f$ is bounded on bounded sets,
    and the iterates satisfy
    \begin{equation}
    \label{eq:smg-stability}
        \mathbb P\!\left(
            \sup_{k\geq0}\|X_k\|<\infty
        \right)=1.
    \end{equation}
\end{enumerate}

Let $(\gamma_k)$ and $(\delta_k)$ be deterministic positive
sequences such that $\delta_{k+1}\leq\delta_k$ and
\begin{equation}
\label{eq:smg-schedule}
    T_N:=\sum_{k=0}^{N-1}\gamma_k\longrightarrow\infty,
    \qquad
    \frac{\gamma_k}{\delta_k^4}\longrightarrow0,
    \qquad
    \frac{\log(\delta_0/\delta_N)}{T_N}\longrightarrow0,
\end{equation}
with $T_0:=0$.
Then
\begin{equation}
\label{eq:smg-weighted-limit}
    \frac1{T_N}\sum_{k=0}^{N-1}
        \gamma_k\|\nabla F_{\delta_k}(X_k)\|^2
    \longrightarrow0
    \qquad\text{almost surely}.
\end{equation}
In particular,
\begin{equation}
\label{eq:smg-liminf}
    \liminf_{k\to\infty}
    \|\nabla F_{\delta_k}(X_k)\|=0
    \qquad\text{almost surely}.
\end{equation}
\end{theo}

\begin{proof}
We first prove the result in case \textup{(i)}.
Lemma~\ref{lem:smg-local-estimates} applies with $M_R=M$
for every $R>0$, so its estimates hold globally.
By Lemma~\ref{lem:smg-noise-estimates},
\(
    \mathbb E[\xi_k\mid\mathcal F_k]=0,
\)
and hence
\(    \mathbb E\!\left[
        \gamma_k
        \langle\nabla F_{\delta_k}(X_k),\xi_k\rangle
        \,\middle|\,\mathcal F_k
    \right]=0
\).
Furthermore, \eqref{eq:smg-gradient-bound} and
\eqref{eq:smg-variance-bound} give
\[
\begin{aligned}
    \mathbb E\!\left[
        \left(
            \gamma_k
            \langle\nabla F_{\delta_k}(X_k),\xi_k\rangle
        \right)^2
        \,\middle|\,\mathcal F_k
    \right]\leq
    \gamma_k^2
    \|\nabla F_{\delta_k}(X_k)\|^2
    \mathbb E[\|\xi_k\|^2\mid\mathcal F_k]\leq
    81d^2M^4
    \left(\kappa-1+\frac{\kappa}{m}\right)
    \frac{\gamma_k^2}{\delta_k^4}.
\end{aligned}
\]
Since $\gamma_k/\delta_k^4\to0$, this sequence of ratios
is bounded. Also,
\[
\begin{aligned}
    \sum_{k=0}^{\infty}
    \frac{\gamma_k}{(1+T_{k+1})^2}
    &\leq
    \sum_{k=0}^{\infty}
    \frac{\gamma_k}{(1+T_k)(1+T_{k+1})}=
    \lim_{N\to\infty}
    \sum_{k=0}^{N-1}
    \left(
        \frac1{1+T_k}-\frac1{1+T_{k+1}}
    \right)=
    \lim_{N\to\infty}
    \left(1-\frac1{1+T_N}\right)
  =1.
\end{aligned}
\]
Consequently,
\[
\begin{aligned}
    \sum_{k=0}^{\infty}
    \frac{\gamma_k^2}
         {\delta_k^4(1+T_{k+1})^2}
    &\leq
    \left(
        \sup_{k\geq0}\frac{\gamma_k}{\delta_k^4}
    \right)
    \sum_{k=0}^{\infty}
    \frac{\gamma_k}{(1+T_{k+1})^2}\leq
    \sup_{k\geq0}\frac{\gamma_k}{\delta_k^4}
    <\infty.
\end{aligned}
\]
The sequence
\[
    Z_n:=
    \sum_{k=0}^{n}
    \frac{
        \gamma_k
        \langle\nabla F_{\delta_k}(X_k),\xi_k\rangle
    }{1+T_{k+1}}
\]
is an $L^2$-bounded martingale with respect to
$(\mathcal F_{n+1})_{n\geq0}$.
It therefore converges almost surely to a finite limit.
Hence, Kronecker's lemma,
 gives
\[
    \frac1{T_N}\sum_{k=0}^{N-1}
        \gamma_k
        \langle\nabla F_{\delta_k}(X_k),\xi_k\rangle
    \longrightarrow0
    \qquad\text{almost surely}.
\]
By the definition of the estimator,
\[
    \|G_{\delta_k,m,n}(X_k;J_k)\|^2
    \leq
    \frac{9d\kappa M^2}{\delta_k^2}.
\]
Using \citet[Lemma 1.2.3]{nesterov2004introductory} together with 
\(
    X_{k+1}-X_k
    =
    -\gamma_k
    \bigl(\nabla F_{\delta_k}(X_k)+\xi_k\bigr),
\)
and with \eqref{eq:smg-lipschitz-bound} gives
\[
\begin{aligned}
    F_{\delta_k}(X_{k+1})
    &\leq
    F_{\delta_k}(X_k)
    -\gamma_k\|\nabla F_{\delta_k}(X_k)\|^2
    -\gamma_k
    \langle\nabla F_{\delta_k}(X_k),\xi_k\rangle+
    \frac{(9d+15)M\gamma_k^2}{2\delta_k^2}
    \|G_{\delta_k,m,n}(X_k;J_k)\|^2\\
    &\leq
    F_{\delta_k}(X_k)
    -\gamma_k\|\nabla F_{\delta_k}(X_k)\|^2
    -\gamma_k
    \langle\nabla F_{\delta_k}(X_k),\xi_k\rangle+
    \frac{9d\kappa (9d+15)M^3}{2}
    \frac{\gamma_k^2}{\delta_k^4}.
\end{aligned}
\]
Combining this with \eqref{eq:smg-scale-bound}, we obtain
\[
\begin{aligned}
    F_{\delta_{k+1}}(X_{k+1})
    &\leq
    F_{\delta_k}(X_k)
    -\gamma_k\|\nabla F_{\delta_k}(X_k)\|^2
    -\gamma_k
    \langle\nabla F_{\delta_k}(X_k),\xi_k\rangle+
    \frac{9d\kappa (9d+15)M^3}{2}
    \frac{\gamma_k^2}{\delta_k^4}
    +\frac{2dM}{\sqrt3}
    \log\frac{\delta_k}{\delta_{k+1}}.
\end{aligned}
\]
Summing from $k=0$ to $N-1$, using
\eqref{eq:smg-value-bound}, and dividing by $T_N$ gives
\[
\begin{aligned}
    \frac1{T_N}\sum_{k=0}^{N-1}
        \gamma_k\|\nabla F_{\delta_k}(X_k)\|^2
    &\leq
    \frac{2M}{T_N}
    -\frac1{T_N}\sum_{k=0}^{N-1}
        \gamma_k
        \langle\nabla F_{\delta_k}(X_k),\xi_k\rangle+
    \frac{9d\kappa (9d+15)M^3}{2T_N}
    \sum_{k=0}^{N-1}\frac{\gamma_k^2}{\delta_k^4}
    +\frac{2dM}{\sqrt3T_N}
    \log\frac{\delta_0}{\delta_N}.
\end{aligned}
\]
The martingale term tends to zero almost surely.
Moreover, weighted Cesaro averaging gives
\[
    \frac1{T_N}
    \sum_{k=0}^{N-1}\frac{\gamma_k^2}{\delta_k^4}
    =
    \frac1{T_N}
    \sum_{k=0}^{N-1}
        \gamma_k\frac{\gamma_k}{\delta_k^4}
    \longrightarrow0.
\]
The remaining terms tend to zero by
\eqref{eq:smg-schedule}.
This proves \eqref{eq:smg-weighted-limit} in case
\textup{(i)}.

We now consider case \textup{(ii)}.
Fix an integer $R\geq1$ and set
\[
    M:=1+\sup_{\|y\|\leq R+\sqrt d\,\delta_0/2}|f(y)|.
\]
Since $\{\|X_k\|\leq R\}$ is $\mathcal F_k$-measurable,
the conditional calculation in
Lemma~\ref{lem:smg-noise-estimates}, applied on this event,
gives
\[
    \mathbb E\!\left[
        \mathbf 1_{\{\|X_k\|\leq R\}}
        \gamma_k
        \langle\nabla F_{\delta_k}(X_k),\xi_k\rangle
        \,\middle|\,\mathcal F_k
    \right]=0
\]
and
\[
\begin{aligned}
    &\mathbb E\!\left[
        \left(
            \mathbf 1_{\{\|X_k\|\leq R\}}
            \gamma_k
            \langle\nabla F_{\delta_k}(X_k),\xi_k\rangle
        \right)^2
        \,\middle|\,\mathcal F_k
    \right]\leq
    81d^2M^4
    \left(\kappa-1+\frac{\kappa}{m}\right)
    \frac{\gamma_k^2}{\delta_k^4}.
\end{aligned}
\]
A martingale argument analogous to that used in case \textup{(i)} yields
\[
    \frac1{T_N}
    \sum_{k=0}^{N-1}
        \mathbf 1_{\{\|X_k\|\leq R\}}
        \gamma_k
        \langle\nabla F_{\delta_k}(X_k),\xi_k\rangle
    \longrightarrow0
    \qquad\text{almost surely}.
\]

On the event
\(
    \left\{\sup_{k\geq0}\|X_k\|\leq R\right\},
\)
all indicators $\mathbf 1_{\{\|X_k\|\leq R\}}$ are equal to one.
Every segment joining consecutive iterates lies in the
closed ball of radius $R$, so the local estimates used
in the preceding descent argument hold with this value
of $M$.
Arguing as in case \textup{(i)} and using
\eqref{eq:smg-schedule}, we obtain
\eqref{eq:smg-weighted-limit} almost surely on this event.

The martingale convergence holds simultaneously for all
integers $R\geq1$ outside a single null set.
Since \eqref{eq:smg-stability} implies
\[
    \mathbb P\!\left(
        \bigcup_{R=1}^{\infty}
        \left\{\sup_{k\geq0}\|X_k\|\leq R\right\}
    \right)=1,
\]
this proves \eqref{eq:smg-weighted-limit} in case
\textup{(ii)} as well.

Finally, fix a sample path on which
\eqref{eq:smg-weighted-limit} holds.
For every fixed integer $\ell\geq0$ and every $N>\ell$,
positivity of the step sizes gives
\[
\begin{aligned}
    \frac1{T_N}\sum_{k=0}^{N-1}
        \gamma_k\|\nabla F_{\delta_k}(X_k)\|^2
    &\geq
    \frac1{T_N}\sum_{k=\ell}^{N-1}
        \gamma_k\|\nabla F_{\delta_k}(X_k)\|^2\geq
    \frac{T_N-T_\ell}{T_N}
    \inf_{k\geq\ell}
        \|\nabla F_{\delta_k}(X_k)\|^2.
\end{aligned}
\]
Since $T_N\to\infty$, for each fixed $\ell$ we have
\(
    \frac{T_N-T_\ell}{T_N}\longrightarrow1.
\)
Letting $N\to\infty$ and using
\eqref{eq:smg-weighted-limit}, we obtain
\[
    0\geq
    \inf_{k\geq\ell}
        \|\nabla F_{\delta_k}(X_k)\|^2.
\]
The quantities inside the infimum are nonnegative, so
\[
    \inf_{k\geq\ell}
        \|\nabla F_{\delta_k}(X_k)\|^2=0
    \qquad\text{for every }\ell\geq0.
\]
Consequently,
\[
    \liminf_{k\to\infty}
        \|\nabla F_{\delta_k}(X_k)\|^2
    =
    \lim_{\ell\to\infty}
    \inf_{k\geq\ell}
        \|\nabla F_{\delta_k}(X_k)\|^2
    =0.
\]
Since the gradient norms are nonnegative, this implies
\[
    \liminf_{k\to\infty}
        \|\nabla F_{\delta_k}(X_k)\|=0.
\]
The argument applies to every sample path on which
\eqref{eq:smg-weighted-limit} holds, and that event has
probability one. Thus \eqref{eq:smg-liminf} follows
in both cases.

\end{proof}

To interpret \eqref{eq:smg-liminf} as a stationarity
condition for $f$, we use the mollifier subdifferential
associated with the fixed family $(\phi_\delta)_{\delta>0}$.
Following \citet[Section~4]{ermoliev1995mollifier}, define
\begin{equation}\label{eq:smg-mollifier-subdifferential}
    \partial_\phi f(x):=
    \left\{v\in\mathbb R^d:
    \begin{array}{l}
        \text{there exist }\varepsilon_r\downarrow0
        \text{ and }z_r\to x\text{ such that}\\
        \nabla F_{\varepsilon_r}(z_r)\to v
    \end{array}\right\}.
\end{equation}
This outer limit is taken without convexification.

When $\delta_k\to0$, the stability assumption in case
\textup{(ii)} of Theorem~\ref{thm:smg-stationarity}
ensures that a subsequence realizing the limit inferior
in \eqref{eq:smg-liminf} has a convergent further subsequence.
The following corollary identifies its limit as a
mollifier-stationary point.

\begin{coro}
\label{cor:smg-mollifier-stationarity}
Assume that case \textup{(ii)} and the remaining hypotheses
of Theorem~\ref{thm:smg-stationarity} hold and $\delta_k\to0$.
Then almost every sample path admits a subsequence
$k_r\to\infty$ and a point $X_\star\in\mathbb R^d$ such that
\[
    X_{k_r}\to X_\star,
    \qquad
    \nabla F_{\delta_{k_r}}(X_{k_r})\to0,
    \qquad
    0\in\partial_\phi f(X_\star).
\]
\end{coro}

\begin{proof}
Fix a sample path on which the iterates are bounded and
\eqref{eq:smg-liminf} holds.
Choose a subsequence realizing the limit inferior:
\[
    \lim_{r\to\infty}
    \|\nabla F_{\delta_{k_r}}(X_{k_r})\|
    =
    \liminf_{k\to\infty}
    \|\nabla F_{\delta_k}(X_k)\|
    =0.
\]
By the stability assumption in case \textup{(ii)},
\[
    \sup_{r\geq1}\|X_{k_r}\|
    \leq
    \sup_{k\geq0}\|X_k\|
    <\infty.
\]
Passing to a further subsequence, retaining the notation
$k_r$, we therefore have $X_{k_r}\to X_\star$ for some
$X_\star\in\mathbb R^d$.
Along this subsequence,
\[
    \delta_{k_r}\to0,
    \qquad
    X_{k_r}\to X_\star,
    \qquad
    \nabla F_{\delta_{k_r}}(X_{k_r})\to0.
\]
Hence $0\in\partial_\phi f(X_\star)$ by
\eqref{eq:smg-mollifier-subdifferential}.

\end{proof}

\begin{rem}
For any $\gamma_0,\delta_0>0$, the schedule conditions of
Theorem~\ref{thm:smg-stationarity} are satisfied by
\[
    \gamma_k=\gamma_0(k+1)^{-p},
    \qquad
    \delta_k=\delta_0(k+1)^{-q},
    \qquad
    0<4q<p<1.
\]
They are also satisfied when the smoothing scale decreases
logarithmically:
\[
    \gamma_k=\gamma_0(k+1)^{-p},
    \qquad
    \delta_k=\frac{\delta_0}{1+\log(k+1)},
    \qquad
    0<p\leq1.
\]
The schedule used to obtain an explicit finite-time rate in
Corollary~\ref{cor:smg-decreasing-parameters}
has exponent $p=\frac12$, with the additional factor
$[1+\log(k+1)]^{-2}$ in the step size.
\end{rem}
Strong lower semicontinuity also connects mollifier
stationarity with local optimality. Under this additional
assumption, Proposition~\ref{prop:smg-minimization-consistency}
gives
\[
    F_\delta\xrightarrow{\mathrm{epi}}f
    \qquad\text{as }\delta\downarrow0.
\]
Together with $F_\delta\in C^1$, this allows us to apply
the argument of \citet[Theorem~4.7]{ermoliev1995mollifier}
to the present kernel and conclude that every local
minimizer $x$ of $f$ satisfies
\[
    0\in\partial_\phi f(x).
\]
Thus mollifier stationarity is a necessary, but not
sufficient, condition for local optimality.

We now return to the general Borel measurable setting
and derive finite-time bounds for weighted averages of
the expected squared mollified gradient norms.
The proof is inspired by the descent and summation
argument of \citet[Section~2.1]{karimi2019biased}.
We adapt this argument to the sequence of objectives
$F_{\delta_k}$ by combining the conditional moment bounds
with \eqref{eq:smg-scale-bound}, which controls the effect
of changing the smoothing scale between consecutive
iterations.
\begin{theo}
 \label{theo:main_non-regular}
Suppose that $f:\mathbb R^d\to\mathbb R$ is Borel measurable and consider the SMGD iteration
\[
    X_{k+1}=X_k-\gamma_kG_{\delta_k,m,n}(X_k;J_k)\;.
\]
with fixed $m\geq 1$ and $1\leq n\leq d$.

Fix $N\geq 1$ and assume that one of the following conditions holds:
\begin{enumerate}
    \item[(i)] $f$ is globally bounded,
    \[
        |f(x)|\leq M
        \qquad \text{for every }x\in\mathbb R^d,
    \]
    for some $M>0$;

    \item[(ii)] $f$ is bounded on bounded sets and there exists a
    deterministic $R>0$ such that
    \[
        \mathbb P\!\left(
            \max_{0\leq k\leq N}\|X_k\|\leq R
        \right)=1.
    \]
    In this case, set
    \[
         M:=M_R
        :=1+\sup_{\|y\|\leq R+\sqrt d\,\delta_0/2}|f(y)|.
    \]
\end{enumerate}

Assume further that
\[
    0<\delta_{k+1}\leq\delta_k,
    \qquad
    0<\gamma_k\leq
    \frac{\delta_k^2}{\kappa (9d+15) M},
    \qquad k=0,\ldots,N-1,
\]
and define
\[
    T_N:=\sum_{k=0}^{N-1}\gamma_k,
    \qquad T_0:=0.
\]
Then, for every $0\leq\ell<N$,
\begin{equation}\label{eq:avereged_norm_gradient}
\begin{aligned}
&\frac1{T_N-T_\ell}
\sum_{k=\ell}^{N-1}
\gamma_k
\mathbb E\|\nabla F_{\delta_k}(X_k)\|^2
\leq
\frac{4 M}{T_N-T_\ell}
+\frac{9d\kappa (9d+15) M^3}
{m(T_N-T_\ell)}
\sum_{k=\ell}^{N-1}
\frac{\gamma_k^2}{\delta_k^4}
+\frac{4d M}
{\sqrt3(T_N-T_\ell)}
\log\frac{\delta_\ell}{\delta_N}.
\end{aligned}
\end{equation}

\end{theo}
\begin{proof}
In case \textup{(i)}, Lemma~\ref{lem:smg-local-estimates}
applies with $M_R=M$ for every $R>0$, so its estimates
hold globally.
In case \textup{(ii)}, apply that lemma with $M_R=M$.
Since $X_k$ and $X_{k+1}$ belong almost surely to the
closed ball of radius $R$, the segment joining them
lies in the same ball.

By Lemma~\ref{lem:smg-noise-estimates},
\[
    \mathbb E[\xi_k\mid\mathcal F_k]=0,
    \qquad
    \mathbb E[\|\xi_k\|^2\mid\mathcal F_k]
    \leq
    (\kappa-1)\|\nabla F_{\delta_k}(X_k)\|^2
    +\frac{9d\kappa M^2}{m\delta_k^2}.
\]
Consequently, since $\nabla F_{\delta_k}(X_k)$ is bounded and
$\mathcal F_k$-measurable, and $\mathbb E[\xi_k\mid\mathcal{F}_k]=0$, we have
\[
\begin{aligned}
    \mathbb E\!\left[
        \|\nabla F_{\delta_k}(X_k)+\xi_k\|^2
        \,\middle|\,\mathcal F_k
    \right]
    &=
    \|\nabla F_{\delta_k}(X_k)\|^2
    +\mathbb E[\|\xi_k\|^2\mid\mathcal F_k]\leq
    \kappa\|\nabla F_{\delta_k}(X_k)\|^2
    +\frac{9d\kappa M^2}{m\delta_k^2}.
\end{aligned}
\]
Using
\(
    X_{k+1}-X_k
    =
    -\gamma_k\bigl(\nabla F_{\delta_k}(X_k)+\xi_k\bigr),
\) and  by \citet[Lemma 1.2.3]{nesterov2004introductory} together with
\eqref{eq:smg-lipschitz-bound} yields
\[
\begin{aligned}
    F_{\delta_k}(X_{k+1})
    &\leq
    F_{\delta_k}(X_k)
    -\gamma_k\|\nabla F_{\delta_k}(X_k)\|^2
    -\gamma_k
    \langle\nabla F_{\delta_k}(X_k),\xi_k\rangle+
    \frac{(9d+15)M\gamma_k^2}{2\delta_k^2}
    \|\nabla F_{\delta_k}(X_k)+\xi_k\|^2
    \qquad\text{a.s.}.
\end{aligned}
\]
Taking conditional expectations and using the preceding
estimates, we obtain
\[
\begin{aligned}
    \mathbb E[F_{\delta_k}(X_{k+1})\mid\mathcal F_k]
    &\leq
    F_{\delta_k}(X_k)
    -\gamma_k\|\nabla F_{\delta_k}(X_k)\|^2+
    \frac{(9d+15)M\gamma_k^2}{2\delta_k^2}
    \left(
        \kappa\|\nabla F_{\delta_k}(X_k)\|^2
        +\frac{9d\kappa M^2}{m\delta_k^2}
    \right)\\
    &=
    F_{\delta_k}(X_k)
    -\gamma_k
    \left(
        1-\frac{\kappa (9d+15)M\gamma_k}{2\delta_k^2}
    \right)
    \|\nabla F_{\delta_k}(X_k)\|^2+
    \frac{9d\kappa (9d+15)M^3}{2m}
    \frac{\gamma_k^2}{\delta_k^4}\\
    &\leq
    F_{\delta_k}(X_k)
    -\frac{\gamma_k}{2}
    \|\nabla F_{\delta_k}(X_k)\|^2
    +\frac{9d\kappa (9d+15)M^3}{2m}
    \frac{\gamma_k^2}{\delta_k^4},
\end{aligned}
\]
where the last inequality follows from
$\kappa (9d+15)M\gamma_k/\delta_k^2\leq 1$.

By \eqref{eq:smg-scale-bound},
\(
    \left|
        F_{\delta_{k+1}}(X_{k+1})
        -F_{\delta_k}(X_{k+1})
    \right|
    \leq
    \frac{2dM}{\sqrt3}
    \log\frac{\delta_k}{\delta_{k+1}}
   \) almost surely.
Combining these inequalities and taking expectations gives
\[
\begin{aligned}
    \frac{\gamma_k}{2}
    \mathbb E\|\nabla F_{\delta_k}(X_k)\|^2
    &\leq
    \mathbb E[F_{\delta_k}(X_k)]
    -\mathbb E[F_{\delta_{k+1}}(X_{k+1})]+
    \frac{9d\kappa (9d+15)M^3}{2m}
    \frac{\gamma_k^2}{\delta_k^4}
    +\frac{2dM}{\sqrt3}
    \log\frac{\delta_k}{\delta_{k+1}}.
\end{aligned}
\]
Summing from $k=\ell$ to $N-1$, the objective differences
and the logarithms telescope. Hence
\[
\begin{aligned}
    \frac12
    \sum_{k=\ell}^{N-1}
    \gamma_k
    \mathbb E\|\nabla F_{\delta_k}(X_k)\|^2
    &\leq
    \mathbb E[F_{\delta_\ell}(X_\ell)]
    -\mathbb E[F_{\delta_N}(X_N)]+
    \frac{9d\kappa (9d+15)M^3}{2m}
    \sum_{k=\ell}^{N-1}
    \frac{\gamma_k^2}{\delta_k^4}
    +\frac{2dM}{\sqrt3}
    \log\frac{\delta_\ell}{\delta_N}\\
    &\leq
    2M
    +\frac{9d\kappa (9d+15)M^3}{2m}
    \sum_{k=\ell}^{N-1}
    \frac{\gamma_k^2}{\delta_k^4}
    +\frac{2dM}{\sqrt3}
    \log\frac{\delta_\ell}{\delta_N},
\end{aligned}
\]
where the last inequality uses
\eqref{eq:smg-value-bound}.
Since
\[
    T_N-T_\ell
    =\sum_{k=\ell}^{N-1}\gamma_k>0,
\]
multiplication by $2/(T_N-T_\ell)$ proves
\eqref{eq:avereged_norm_gradient}.
\end{proof}
We first consider a prescribed horizon $N$ and choose the
step size and smoothing scale accordingly, keeping both
constant throughout the iteration. The following corollary
applies Theorem~\ref{theo:main_non-regular} to obtain bounds
on the averaged squared gradient norms and on the expected
squared gradient norm at a uniformly sampled iterate.

\begin{coro}
\label{cor:smg-constant-parameters}
Assume the hypotheses of
Theorem~\ref{theo:main_non-regular}, with $M$ independent of $N$.
For a prescribed horizon $N\geq1$, choose constants
$\delta>0$ and $\gamma>0$ satisfying
\[
    \gamma\leq\frac{\delta^2}{\kappa (9d+15)M},
\]
and use
\[
    \delta_k=\delta,
    \qquad
    \gamma_k=\gamma
\]
throughout the iteration. The constants $\delta$ and $\gamma$
may depend on $N$.

Let $\tau_N$ be drawn before starting the iteration,
independently of the algorithmic samples and $X_0$, and uniformly on
$\{0,\ldots,N-1\}$, and return $X_{\tau_N}$. Then
\[
    \frac1N\sum_{k=0}^{N-1}
        \mathbb E\|\nabla F_\delta(X_k)\|^2
    =
    \mathbb E\|\nabla F_\delta(X_{\tau_N})\|^2
    =
    \mathcal O\!\left(
        \frac1{N\gamma}
        +\frac{\kappa\gamma}{m\delta^4}
    \right).
\]
In particular,
\[
    \delta\asymp\frac1{\log(N+1)},
    \qquad
    \gamma\asymp\frac{\delta^2}{\sqrt N},
\]
implies that for all sufficiently large $N$, the step-size
condition holds and
\[
    \frac1N\sum_{k=0}^{N-1}
        \mathbb E\|\nabla F_\delta(X_k)\|^2
    =
    \mathbb E\|\nabla F_\delta(X_{\tau_N})\|^2
    =
    \mathcal O\!\left(
        \frac{\log^2(N+1)}{\sqrt N}
    \right).
\]
\end{coro}

\begin{proof}
Since $T_N=N\gamma$ and $\delta_N=\delta_0=\delta$,
Theorem~\ref{theo:main_non-regular}, applied with $\ell=0$,
gives the first estimate. The equality follows from the
independence and uniform distribution of $\tau_N$.

For the specified choice of parameters,
\[
    \frac{\gamma}{\delta^2}
    =\mathcal O(N^{-1/2})\longrightarrow0,
\]
so the step-size condition holds for all sufficiently large
$N$. Moreover,
\[
\begin{aligned}
    \frac1{N\gamma}
    +\frac{\kappa\gamma}{m\delta^4}
    &=
    \mathcal O\!\left(
        \frac{1+\kappa/m}{\delta^2\sqrt N}
    \right)=
    \mathcal O\!\left(
        \frac{\log^2(N+1)}{\sqrt N}
    \right),
\end{aligned}
\]
which proves the claimed rate.
\end{proof}

We next consider step sizes and smoothing scales that
decrease with the iteration index. Applying
Theorem~\ref{theo:main_non-regular} with
$\ell=\lfloor N/2\rfloor$ gives bounds for weighted averages
over the last half of the iterates and for the corresponding
randomly stopped iterate. The following corollary gives
explicit rates for logarithmic and polynomial decreases
of the smoothing scale.
\begin{coro}
\label{cor:smg-decreasing-parameters}
Assume the hypotheses of
Theorem~\ref{theo:main_non-regular} for every $N\geq1$,
with $M$ independent of $N$.
Let $\delta_k\downarrow0$ and choose
\[
    \gamma_k
    =
    \frac{\gamma_0}{\delta_0^2}
    \frac{\delta_k^2}{\sqrt{k+1}},
    \qquad
    0<\gamma_0\leq
    \frac{\delta_0^2}{\kappa (9d+15)M}.
\]

For $N\geq2$, put $\ell=\lfloor N/2\rfloor$.
Before starting the iteration, draw $\tau_N$ independently
of the algorithmic samples and $X_0$, with
\[
    \mathbb P(\tau_N=k)
    =
    \frac{\gamma_k}{T_N-T_\ell},
    \qquad k=\ell,\ldots,N-1,
\]
and return $X_{\tau_N}$. Then
\[
\begin{aligned}
    \frac1{T_N-T_\ell}
    \sum_{k=\ell}^{N-1}
        \gamma_k
        \mathbb E\|\nabla F_{\delta_k}(X_k)\|^2
    &=
    \mathbb E
        \|\nabla F_{\delta_{\tau_N}}(X_{\tau_N})\|^2=
    \mathcal O\!\left(
        \frac{
            1+\kappa/m+\log(\delta_\ell/\delta_N)
        }{\delta_N^2\sqrt N}
    \right).
\end{aligned}
\]

In particular, if
\(
    \delta_k=\frac{\delta_0}{1+\log(k+1)},
\)
then
\[
\begin{aligned}
   \ \mathbb E
        \|\nabla F_{\delta_{\tau_N}}(X_{\tau_N})\|^2=
    \mathcal O\!\left(
        \frac{\log^2(N+1)}{\sqrt N}
    \right).
\end{aligned}
\]
If instead
\(
    \delta_k=\delta_0(k+1)^{-p},\ 
 0<p<\frac14,
\)
then
\[
\begin{aligned}
    \mathbb E
        \|\nabla F_{\delta_{\tau_N}}(X_{\tau_N})\|^2=
    \mathcal O\!\left(N^{-(1/2-2p)}\right).
\end{aligned}
\]
\end{coro}

\begin{proof}
The step-size condition holds because
\[
    \frac{\gamma_k}{\delta_k^2}
    =
    \frac{\gamma_0}{\delta_0^2\sqrt{k+1}}
    \leq\frac1{\kappa (9d+15)M}.
\]
The equality between the weighted average and the expected
squared gradient at $X_{\tau_N}$ follows from the independence
and distribution of $\tau_N$.

Since $(\delta_k)$ is nonincreasing,
\[
\begin{aligned}
    T_N-T_\ell
    &=
    \frac{\gamma_0}{\delta_0^2}
    \sum_{k=\ell}^{N-1}
        \frac{\delta_k^2}{\sqrt{k+1}}\geq
    \frac{\gamma_0}{\delta_0^2}
    \frac{(N-\ell)\delta_N^2}{\sqrt N}\geq
    \frac{\gamma_0}{2\delta_0^2}
    \delta_N^2\sqrt N.
\end{aligned}
\]
Moreover,
\[
\begin{aligned}
    \sum_{k=\ell}^{N-1}
        \frac{\gamma_k^2}{\delta_k^4}
    &=
    \frac{\gamma_0^2}{\delta_0^4}
    \sum_{k=\ell}^{N-1}\frac1{k+1}\leq
    \frac{\gamma_0^2}{\delta_0^4}
    \frac{N-\ell}{\ell+1}
    \leq
    \frac{\gamma_0^2}{\delta_0^4}.
\end{aligned}
\]
Substituting these bounds into
Theorem~\ref{theo:main_non-regular} proves the general estimate.

For the logarithmic schedule,
\[
    \frac{\delta_\ell}{\delta_N}
    =
    \frac{1+\log(N+1)}{1+\log(\ell+1)}
    \leq 1+\log2,
\]
whereas for the polynomial schedule,
\[
    \frac{\delta_\ell}{\delta_N}
    =
    \left(\frac{N+1}{\ell+1}\right)^p
    \leq2^p.
\]
Thus $\log(\delta_\ell/\delta_N)=\mathcal O(1)$ in both
cases. Substitution of the corresponding value of $\delta_N$
proves the stated rates.
\end{proof}

\section{Convergence under the Polyak--\L{}ojasiewicz inequality}
\label{sec:pl-smooth}
In this section, we study SMGD for smooth objectives
satisfying the Polyak--{\L}ojasiewicz (PL) condition.
Throughout, $f:\mathbb R^d\to\mathbb R$ is continuously
differentiable, $f_*:=\inf_{x\in\mathbb R^d}f(x)>-\infty$,
and
\begin{equation}\label{eq:pl-smooth-assumptions}
    \|\nabla f(x)-\nabla f(z)\|\leq L\|x-z\|,
    \qquad
    \frac12\|\nabla f(x)\|^2
    \geq\mu\bigl(f(x)-f_*\bigr),
    \qquad x,z\in\mathbb R^d,
\end{equation}
where $0<\mu\leq L$.
The second inequality is the PL condition.
Neither convexity nor global boundedness of $f$ is
assumed, and no a priori boundedness assumption on
the iterates is required.

We consider the SMGD iteration \eqref{eq:smg-iteration}
under the sampling assumptions stated above, with fixed
$m\geq1$ and $1\leq n\leq d$, a constant step size $\gamma>0$,
and a deterministic sequence of positive smoothing
scales $(\delta_k)$.
Function values are evaluated exactly, and we assume
$\mathbb E[f(X_0)-f_*]<\infty$.

The analysis combines the descent lemma with the PL
inequality, following the standard argument described
by \citet[Sections~2 and~3.3]{karimi2016linear}.
We control the smoothing bias and the sampling error
separately, as in the analysis of biased stochastic
approximation
\citep[Lemma~1 and Section~2.1]{karimi2019biased}
and biased gradient methods under PL
\citep[Lemma~2 and Section~4.3]{ajalloeian2020biased}.
We adapt these arguments using explicit bias and variance
bounds for $G_{\delta,m,n}$.

We obtain bounds and convergence rates for the expected
objective gap and squared gradient norms at each iterate,
together with almost-sure convergence results under
summability conditions on the smoothing scales.

The following lemma uses the Lipschitz continuity of
$\nabla f$ to refine the estimates of
Lemmas~\ref{lem:smg-local-estimates}
and~\ref{lem:smg-noise-estimates}
and to provide bounds on the smoothing bias.
\begin{lem}
\label{lem:pl-smooth-moments}
Suppose that $f:\mathbb R^d\to\mathbb R$ is continuously
differentiable and $\nabla f$ is globally $L$-Lipschitz.
Let $m\geq1$ and $1\leq n \leq d$ be integers, and put $\kappa:=d/n$.
Let $J$ be a uniform subset of $\{1,\ldots,d\}$ of
cardinality $n$, independent of the coordinate samples,
and assume that the replicates within each coordinate
batch are independent. For $x\in\mathbb R^d$ and $\delta>0$,
let
\[
    V_\delta(x):=\int_{\mathbb R^d}
        \|\nabla f(x-y)-\nabla F_\delta(x)\|^2\phi_\delta(y)\,dy.
\]
Then $\nabla F_\delta$ is globally $L$-Lipschitz and,
for every $x\in\mathbb R^d$ and $\delta>0$,
\begin{align}
    |F_\delta(x)-f(x)|
    &\leq
    \frac{Ld}{40}\delta^2,
    \label{eq:pl-smooth-value-bias}\\
    V_\delta(x)+\|\nabla F_\delta(x)-\nabla f(x)\|^2
    &\leq
    \frac{L^2d}{20}\delta^2.
    \label{eq:pl-smooth-gradient-bias}
\end{align}
Moreover,
\[
    \mathbb E[G_{\delta,m,n}(x;J)]
    =\nabla F_\delta(x)
\]
and
\begin{equation}
\label{eq:pl-smooth-variance}
\begin{aligned}
    \mathbb E\|G_{\delta,m,n}(x;J)-\nabla F_\delta(x)\|^2
    &\leq
    \left(\kappa-1+\frac{\kappa}{2m}\right)\|\nabla F_\delta(x)\|^2
       +\frac{3\kappa}{2m}V_\delta(x)\\
    &\leq
    \left(\kappa-1+\frac{\kappa}{2m}\right)\|\nabla F_\delta(x)\|^2
       +\frac{3d\kappa L^2}{40m}\delta^2.
\end{aligned}
\end{equation}
\end{lem}
\begin{proof}
Let $W_\delta$ be a random variable with density  $\phi_\delta(y)=    \prod_{i=1}^d\beta_\delta(y_i)$, as in \eqref{eq:kernel}. Its coordinates are
centered and have variance $\delta^2/20$, so
$\mathbb EW_\delta=0$ and $\mathbb E\|W_\delta\|^2=d\delta^2/20$.
Since $\nabla f$ is $L-$Lipschitz,
\[
    |f(x-W_\delta)-f(x)+\langle\nabla f(x),W_\delta\rangle|
        \leq \frac L2\|W_\delta\|^2 .
\]
Taking expectations proves \eqref{eq:pl-smooth-value-bias}.
Differentiation under the integral gives
$\nabla F_\delta(x)=\mathbb E[\nabla f(x-W_\delta)]$.
Expanding the square around the mean therefore gives
\[
\begin{aligned}
V_\delta(x)+\|\nabla F_\delta(x)-\nabla f(x)\|^2
    &=\mathbb E\|\nabla f(x-W_\delta)-\nabla f(x)\|^2\leq L^2\mathbb E\|W_\delta\|^2
     =\frac{L^2d}{20}\delta^2,
\end{aligned}
\]
which proves \eqref{eq:pl-smooth-gradient-bias}.
Furthermore,
\[
    \|\nabla F_\delta(x)-\nabla F_\delta(z)\|
    \leq \mathbb E\|\nabla f(x-W_\delta)-\nabla f(z-W_\delta)\|
    \leq L\|x-z\|,
\]
hence $\nabla F_\delta$ is globally $L$-Lipschitz.

For the variance bound, fix $j$ and consider the single
coordinate estimate $D_{\delta,j}(x)$ defined in the proof
of Lemma~\ref{lem:smg-noise-estimates}. Write $Y=Y_{\delta,j}$,
$S=-Y^j$ and $A=3S/\delta$. Conditionally on $Y$, let $Z$
agree with $Y$ in the coordinates $i\ne j$ and let $Z^j$
be uniform on $[-S,S]$. The two evaluation points used in $D_{\delta,j}(x)$ differ
only in coordinate $j$, where they have values $x_j+S$
and $x_j-S$. Integrating along this segment gives
\[
    D_{\delta,j}(x)
    =A\,\mathbb E[\partial_j f(x-Z)\mid Y].
\]
We claim that for every bounded measurable $h$,
$\mathbb E[Ah(Z)]=\mathbb E[h(W)]$. Indeed, by \eqref{eq:y_coord_distribution}, $S$ has density
$8s/\delta^2$ on $[0,\delta/2]$. For $|t|\leq\delta/2$,
the density at $t$ of the measure
$B\mapsto\mathbb E[A\mathbf 1_{\{Z^j\in B\}}]$ is
\[
    \int_{|t|}^{\delta/2}\frac{8s}{\delta^2}
        \frac{3s}{\delta}\frac{1}{2s}\,ds
    =\frac{6}{\delta}\left(\frac14-\frac{t^2}{\delta^2}\right)
    =\beta_\delta(t),
\]
which proves the claim, as it is exactly the density of $W^j_\delta$.
Hence, conditional Jensen's inequality
yields
\[
    \mathbb E|D_{\delta,j}(x)|^2
    \leq\mathbb E[A^2|\partial_j f(x-Z)|^2]
    \leq \frac32\,\mathbb E|\partial_j f(x-W)|^2 .
\]
as $0\leq A\leq3/2$.
The gradient is bounded, since integration is restricted to a compact region $[-\delta/2,\delta/2]^d$. Using $\mathbb E D_{\delta,j}(x)=\partial_jF_\delta(x)$
and summing over the coordinates gives
\[
\begin{aligned}
    \sum_{j=1}^d \operatorname{Var}(D_{\delta,j}(x))
    \leq \frac32\,\mathbb E\|\nabla f(x-W)\|^2
                   -\|\nabla F_\delta(x)\|^2
    =\frac32 V_\delta(x) + \frac12\|\nabla F_\delta(x)\|^2
\end{aligned}
\]
Equality $\mathbb E[G_{\delta,m,n}(x;J)]
    =\nabla F_\delta(x)$ follows from \eqref{eq:difF-E} and uniform
coordinate selection. Substituting the above inequality into \eqref{eq:variance_equality}
gives \eqref{eq:pl-smooth-variance}.
\end{proof}

Combining these estimates with the PL condition gives
the following bounds for the expected objective gap
and squared gradient norms at each iterate.
\begin{theo}
\label{thm:pl-smooth-last-iterate}
Let $f:\mathbb R^d\to\mathbb R$ be $L$-smooth and satisfy
the Polyak--{\L}ojasiewicz condition
\eqref{eq:pl-smooth-assumptions}, with $0<\mu\leq L$.
Consider the SMGD iteration \eqref{eq:smg-iteration}
under the sampling assumptions stated above, with fixed
$m\geq1$, $1\leq n\leq d$, and a constant step size satisfying
\begin{equation}\label{eq:pl-smooth-step}
    0<\gamma\leq
    \frac{n}{dL(1+1/(2m))}.
\end{equation}
Assume that $\mathbb E[f(X_0)-f_*]<\infty$, and put
$\kappa:=d/n$ and $\rho:=1-\mu\gamma\in(0,1)$.

For any deterministic sequence of positive smoothing
scales $(\delta_k)$ and every $k\geq0$,
\begin{equation}\label{eq:pl-smooth-recursion}
\begin{aligned}
    \mathbb E[f(X_{k+1})-f_*]
    &\leq
    \rho\,\mathbb E[f(X_k)-f_*]+
    \frac{\gamma L^2d}{40}\delta_k^2.
\end{aligned}
\end{equation}
Consequently, for every $k\geq1$,
\begin{equation}\label{eq:pl-smooth-unrolled}
\begin{aligned}
    \mathbb E[f(X_k)-f_*]
    &\leq
    \rho^k\mathbb E[f(X_0)-f_*]+
    \frac{\gamma L^2d}{40}
    \sum_{i=0}^{k-1}\rho^{k-1-i}\delta_i^2.
\end{aligned}
\end{equation}
Moreover, for every $k\geq0$,
\begin{align}
    \mathbb E\|\nabla f(X_k)\|^2
    &\leq
    2L\,\mathbb E[f(X_k)-f_*],
    \label{eq:pl-smooth-true-gradient}\\
    \mathbb E\|\nabla F_{\delta_k}(X_k)\|^2
    &\leq
    2L\,\mathbb E[f(X_k)-f_*]
    +\frac{L^2d}{20}\delta_k^2.
    \label{eq:pl-smooth-mollified-gradient}
\end{align}
Thus, if $\delta_k\to0$, the expected objective gap and
both expected squared gradient norms converge to zero.
\end{theo}

\begin{proof}
\citet[Lemma 1.2.3]{nesterov2004introductory} gives, for every $x\in\mathbb R^d$,
\[
    f_*\leq f\!\left(x-\frac1L\nabla f(x)\right)
       \leq f(x)-\frac1{2L}\|\nabla f(x)\|^2 .
\]
Hence
\[\|\nabla f(x)\|^2\leq2L(f(x)-f_*).\]
By Lemma~\ref{lem:pl-smooth-moments}, $\nabla F_\delta$
is also $L$-Lipschitz. Since $\inf F_\delta\geq f_*$,
the same argument and \eqref{eq:pl-smooth-value-bias} give
\[
    \|\nabla F_\delta(x)\|^2
    \leq2L(F_\delta(x)-\inf F_\delta)
    \leq2L(f(x)-f_*)+\frac{L^2d}{20}\delta^2 .
\]
Taking expectations in the above inequalities proves \eqref{eq:pl-smooth-true-gradient} and \eqref{eq:pl-smooth-mollified-gradient}.

Fix $x$ and $\delta$, and write $g=\nabla f(x)$,
$g_\delta=\nabla F_\delta(x)$ and $G=G_{\delta,m,n}(x;J)$.
By
Lemma~\ref{lem:pl-smooth-moments}, $\mathbb E G=g_\delta$ and
\[
    \mathbb E\|G\|^2
    \leq \kappa\left(1+\frac1{2m}\right)\|g_\delta\|^2
          +\frac{3\kappa}{2m}V_\delta(x).
\]
\citet[Lemma 1.2.3]{nesterov2004introductory} applied to $f$ and the identity
$2\langle g,g_\delta\rangle
=\|g\|^2+\|g_\delta\|^2-\|g-g_\delta\|^2$ therefore yield
\[
\begin{aligned}
    \mathbb E f(x-\gamma G)
    &\leq f(x)-\gamma\langle g,g_\delta\rangle
           +\frac{L\gamma^2}{2}\mathbb E\|G\|^2\\
    &\leq f(x)-\frac{\gamma}{2}\|g\|^2
       -\frac{\gamma}{2}
           \left[1-\kappa L\gamma\left(1+\frac1{2m}\right)\right]
           \|g_\delta\|^2\\
    &\qquad+\frac{\gamma}{2}
       \left[\|g-g_\delta\|^2+\frac{3\kappa L\gamma}{2m}
                                      V_\delta(x)\right].
\end{aligned}
\]
Under \eqref{eq:pl-smooth-step}, the coefficient of
$\|g_\delta\|^2$ is nonpositive and
$3\kappa L\gamma/(2m)\leq3/(2m+1)\leq1$.
Thus \eqref{eq:pl-smooth-gradient-bias} bounds the last
bracket by $L^2d\delta^2/20$.

The samples at iteration $k$ are independent of $\mathcal F_k$.
Applying the preceding inequality at $x=X_k$, $\delta=\delta_k$
gives
\begin{align}
    \mathbb E[f(X_{k+1})-f_*\mid\mathcal F_k]
    &\leq f(X_k)-f_*-\frac{\gamma}{2}\|\nabla f(X_k)\|^2
              +\frac{\gamma L^2d}{40}\delta_k^2\nonumber\\
    & \leq \rho(f(X_k)-f_*)+\frac{\gamma L^2d\delta_k^2}{40},\label{eq:pl-smooth-conditional-descent}
\end{align}
by the PL condition.
Taking full expectation on both sides
now proves \eqref{eq:pl-smooth-recursion}, and iterating
it gives \eqref{eq:pl-smooth-unrolled}.

Finally, suppose that $\delta_k\to0$.
Splitting the sum at $\lfloor k/2\rfloor$ gives
\[
\begin{aligned}
    \sum_{i=0}^{k-1}\rho^{k-1-i}\delta_i^2
    &=
    \sum_{i=0}^{\lfloor k/2\rfloor-1}
        \rho^{k-1-i}\delta_i^2
    +
    \sum_{i=\lfloor k/2\rfloor}^{k-1}
        \rho^{k-1-i}\delta_i^2\\
    &\leq
    \frac{\rho^{k/2}}{1-\rho}
    \sup_{i\geq0}\delta_i^2
    +
    \frac1{1-\rho}
    \sup_{i\geq\lfloor k/2\rfloor}\delta_i^2
    \longrightarrow0.
\end{aligned}
\]
Indeed, $\delta_k\to0$ implies that
$\sup_{i\geq0}\delta_i^2<\infty$ and
$\sup_{i\geq\lfloor k/2\rfloor}\delta_i^2\to0$,
while $\rho^{k/2}\to0$.
It follows from \eqref{eq:pl-smooth-unrolled} that
the expected objective gap converges to zero.
The two gradient limits then follow from
\eqref{eq:pl-smooth-true-gradient} and
\eqref{eq:pl-smooth-mollified-gradient}.
\end{proof}

The following corollary gives explicit bounds for a fixed
smoothing scale and convergence rates for polynomially
and geometrically decreasing smoothing scales.
\begin{coro}
\label{cor:pl-smooth-bandwidths}
Under the assumptions of
Theorem~\ref{thm:pl-smooth-last-iterate}, for every $k\geq0$ a fixed smoothing
scale $\delta_k=\delta>0$ gives
\begin{equation}\label{eq:pl-smooth-fixed}
\begin{aligned}
    \mathbb E[f(X_k)-f_*]
    &\leq
    \rho^k\mathbb E[f(X_0)-f_*]+
    \frac{L^2d\delta^2}{40\mu}(1-\rho^k).
\end{aligned}
\end{equation}

If $\delta_k=\delta_0(k+1)^{-q}$, with $\delta_0>0$
and $q>0$, then, as $k\to\infty$,
\begin{equation}\label{eq:pl-smooth-polynomial}
\begin{aligned}
    \mathbb E[f(X_k)-f_*]
    &=\mathcal O(k^{-2q}),\\
    \mathbb E\|\nabla f(X_k)\|^2
    +\mathbb E\|\nabla F_{\delta_k}(X_k)\|^2
    &=\mathcal O(k^{-2q}).
\end{aligned}
\end{equation}

If $\delta_k=\delta_0r^{k/2}$, with $\delta_0>0$
and $0<r<1$, then, for every $k\geq1$,
\begin{equation}\label{eq:pl-smooth-geometric}
\begin{aligned}
    \mathbb E[f(X_k)-f_*]
    &\leq
    \rho^k\mathbb E[f(X_0)-f_*]+
    \frac{\gamma L^2d\delta_0^2}{40}
    \begin{cases}
        \displaystyle\frac{\rho^k-r^k}{\rho-r},
        & r\ne\rho,\\[12pt]
        k\rho^{k-1},
        & r=\rho.
    \end{cases}
\end{aligned}
\end{equation}
In particular, if $r<\rho$, the expected objective gap
and both expected squared gradient norms are
$\mathcal O(\rho^k)$.

The corresponding expected gradient norms are
$\mathcal O(k^{-q})$ in the polynomial case and
$\mathcal O(\rho^{k/2})$ in the geometric case with
$r<\rho$.
\end{coro}

\begin{proof}
For fixed and geometric smoothing scales,
\eqref{eq:pl-smooth-fixed} and
\eqref{eq:pl-smooth-geometric} follow by evaluating
the geometric sums in \eqref{eq:pl-smooth-unrolled},
using $1-\rho=\mu\gamma$ in the fixed-scale case.
If $r<\rho$, then
\[
    \frac{\rho^k-r^k}{\rho-r}
    \leq\frac{\rho^k}{\rho-r},
\]
which gives the asserted geometric rate for the
expected objective gap.

For polynomial smoothing scales, splitting the sum
at $\lfloor k/2\rfloor$ gives, for $k\geq2$,
\[
\begin{aligned}
    \sum_{i=0}^{k-1}\rho^{k-1-i}\delta_i^2
    &=
    \delta_0^2
    \sum_{i=0}^{k-1}\rho^{k-1-i}(i+1)^{-2q}\leq
    \frac{\delta_0^2}{1-\rho}
    \left(
        \rho^{k/2}
        +(\lfloor k/2\rfloor+1)^{-2q}
    \right)
    =\mathcal O(k^{-2q}).
\end{aligned}
\]
Since the initial term in
\eqref{eq:pl-smooth-unrolled} decays geometrically,
this proves the polynomial rate for the expected
objective gap.

The rates for the expected squared gradient norms
follow from \eqref{eq:pl-smooth-true-gradient} and
\eqref{eq:pl-smooth-mollified-gradient}, since
$\delta_k^2=\mathcal O(k^{-2q})$ in the polynomial
case and $\delta_k^2=\mathcal O(\rho^k)$ in the
geometric case with $r<\rho$.
Finally, Cauchy--Schwarz gives the stated rates for
the expected gradient norms.

\end{proof}

The preceding bounds also yield almost-sure convergence
results under additional summability conditions on
the smoothing scales.
\begin{coro}
\label{cor:pl-smooth-almost-sure}
Under the assumptions of
Theorem~\ref{thm:pl-smooth-last-iterate},
if $\sum_{k=0}^{\infty}\delta_k^2<\infty$, then
\[
    f(X_k)\longrightarrow f_*,
    \qquad
    \nabla f(X_k)\longrightarrow0,
    \qquad
    \nabla F_{\delta_k}(X_k)\longrightarrow0
    \quad\text{almost surely}.
\]
If, more strongly, $\sum_{k=0}^{\infty}\delta_k<\infty$,
then
\[
    \sum_{k=0}^{\infty}\|X_{k+1}-X_k\|<\infty,
    \qquad
    X_k\longrightarrow
    X_\infty\in\operatorname*{argmin}f
    \quad\text{almost surely},
\]
and
\[
    \mathbb E\|X_k-X_\infty\|\longrightarrow0.
\]
If additionally $\mathbb E\|X_0\|<\infty$, this convergence
also holds in $L^1$.
The stronger summability condition is satisfied by every
geometric smoothing schedule and by polynomial schedules
with exponent $q>1$.
\end{coro}

\begin{proof}
Summing \eqref{eq:pl-smooth-recursion} and using
$f(X_N)-f_*\geq0$, we obtain
\[
\begin{aligned}
    \mu\gamma
    \sum_{k=0}^{N-1}\mathbb E[f(X_k)-f_*]
    &\leq
    \mathbb E[f(X_0)-f_*]+
    \frac{\gamma L^2 d}{40}
    \sum_{k=0}^{N-1}\delta_k^2.
\end{aligned}
\]
Thus, if $\sum_{k=0}^{\infty}\delta_k^2<\infty$,
letting $N\to\infty$ gives
\(
    \sum_{k=0}^{\infty}\mathbb E[f(X_k)-f_*]<\infty\). Hence,
by Tonelli's theorem, $ \mathbb E\left(\sum_{k=0}^{\infty}[f(X_k)-f_*]\right)<\infty$, and by Markov's inequality
\(
    \sum_{k=0}^{\infty}\bigl(f(X_k)-f_*\bigr)<\infty\) almost surely. Therefore $f(X_k)\to f_*$ almost surely.
Since $\delta_k\to0$, the pointwise gradient bounds
established in the proof of
Theorem~\ref{thm:pl-smooth-last-iterate}
give both gradient limits.

Suppose now that
$\sum_{k=0}^{\infty}\delta_k<\infty$.
Taking square roots in \eqref{eq:pl-smooth-unrolled},
using
$\sqrt{\sum_i a_i}\leq\sum_i\sqrt{a_i}$
for $a_i\geq0$, and summing the resulting geometric
series yields
\[
\begin{aligned}
    \sum_{k=0}^{\infty}
    \sqrt{\mathbb E[f(X_k)-f_*]}
    &\leq
    \frac{\sqrt{\mathbb E[f(X_0)-f_*]}}
         {1-\sqrt{\rho}}+
    \frac{L\sqrt{d\gamma/40}}{1-\sqrt\rho}
    \sum_{k=0}^{\infty}\delta_k
    <\infty.
\end{aligned}
\]
Lemma~\ref{lem:pl-smooth-moments}, together with
\eqref{eq:pl-smooth-true-gradient} and
\eqref{eq:pl-smooth-mollified-gradient}, gives
\[
\begin{aligned}
    \mathbb E\|G_{\delta_k,m,n}(X_k;J_k)\|^2
    &\leq
    2\kappa L\left(1+\frac1{2m}\right)
    \mathbb E[f(X_k)-f_*]+
    \frac{\kappa L^2d}{20}\left(1 + \frac{2}{m}\right)
    \delta_k^2.
\end{aligned}
\]
Consequently, Cauchy--Schwarz and the preceding
summability estimates imply
\[
\begin{aligned}
    \sum_{k=0}^{\infty}
    \mathbb E\|X_{k+1}-X_k\|
    &\leq
    \gamma\sum_{k=0}^{\infty}
    \left(
        \mathbb E\|G_{\delta_k,m,n}(X_k;J_k)\|^2
    \right)^{1/2}
    <\infty.
\end{aligned}
\]
Tonelli's theorem together with Markov's inequality therefore gives finite path length
almost surely, so $(X_k)$ converges almost surely
to a random vector $X_\infty$.
Since $\sum_{k=0}^\infty\delta_k<\infty$ implies
$\sum_{k=0}^\infty\delta_k^2<\infty$, the first part of the proof
and continuity of $f$ yield $f(X_\infty)=f_*$ almost surely.
Moreover,
\[
    \mathbb E\|X_k-X_\infty\|
    \leq
    \sum_{i=k}^{\infty}
    \mathbb E\|X_{i+1}-X_i\|
    \longrightarrow0.
\]
If $\mathbb E\|X_0\|<\infty$, finite expected path length
also implies that every $X_k$ and $X_\infty$ are integrable.
The preceding estimate then proves convergence in $L^1$.

\end{proof}

\begin{rem}
Classical analyses of SGD under the PL condition and
a uniform bound on the stochastic-gradient second moments
give an expected objective-gap bound consisting of a
geometrically decaying term and a residual term proportional
to the constant step size.
With a suitable decreasing step size, these analyses give
an $\mathcal O(k^{-1})$ bound; see
\citet[Section~3.3, Theorem~4]{karimi2016linear}.

For SMGD, the variance estimate
\eqref{eq:pl-smooth-variance} consists of terms involving
squared gradient norms and an additive term proportional
to $\delta_k^2$.
Under the step-size restriction
\eqref{eq:pl-smooth-step}, the gradient terms are absorbed
into the descent estimate, while both the squared smoothing
bias and the remaining variance contribution are of order
$\delta_k^2$.
Consequently,
Theorem~\ref{thm:pl-smooth-last-iterate}
gives convergence of the expected objective gap to zero
whenever $\delta_k\to0$, with $\gamma$, $m$, and $n$
kept fixed.
For $\delta_k=\delta_0r^{k/2}$ with $0<r<\rho$,
Corollary~\ref{cor:pl-smooth-bandwidths} gives the
geometric rate $\mathcal O(\rho^k)$ for the expected
objective gap and both expected squared gradient norms.
For a fixed smoothing scale, the residual bound is
instead of order $\delta^2$.

This behavior is consistent with the PL theory for SGD
whose variance is bounded by a multiple of the squared
gradient norm, where a constant step size can also yield
geometric convergence
\citep[Section~4.3]{ajalloeian2020biased}.
Here, the required variance structure follows from
the construction of the estimator using exact function
evaluations, with the additional smoothing error
controlled by $\delta_k$.
\end{rem}

\begin{rem}
The different schedule conditions in the two sections
reflect the estimates available under their respective
regularity assumptions.
In the Borel measurable setting,
Lemmas~\ref{lem:smg-local-estimates}
and~\ref{lem:smg-noise-estimates} provide upper bounds
proportional to $\delta_k^{-2}$ for both the Lipschitz
constant of $\nabla F_{\delta_k}$ on the relevant region
and the conditional second moment of the estimator.
This dependence on $\delta_k$ leads to the step-size
restriction
\[
    \gamma_k\leq
    \frac{\delta_k^2}{\kappa (9d+15)M}
\]
and the remainder involving
$\gamma_k^2/\delta_k^4$ in
Theorem~\ref{theo:main_non-regular}.
In particular, when $T_N\to\infty$, the condition
$\gamma_k/\delta_k^4\to0$ ensures that
\[
    \frac1{T_N}
    \sum_{k=0}^{N-1}\frac{\gamma_k^2}{\delta_k^4}
    =
    \frac1{T_N}
    \sum_{k=0}^{N-1}
        \gamma_k\frac{\gamma_k}{\delta_k^4}
    \longrightarrow0.
\]
Moreover, comparing consecutive mollified objectives
through \eqref{eq:smg-scale-bound} produces the accumulated
term $\log(\delta_0/\delta_N)$.
This explains the additional condition
$\log(\delta_0/\delta_N)/T_N\to0$
in Theorem~\ref{thm:smg-stationarity}.
These are sufficient conditions derived from estimates
that apply to general objectives satisfying the boundedness
assumptions of that section.

When $f$ is $L$-smooth, the gradient of $F_\delta$
is $L$-Lipschitz uniformly in $\delta$.
Smoothness also controls the function differences entering
the estimator, compensating for its factor $1/\delta$.
Consequently, Lemma~\ref{lem:pl-smooth-moments} bounds
the sampling variance by squared gradient norms and
a term proportional to $\delta_k^2$, while the squared
smoothing bias is also of order $\delta_k^2$.
The gradient terms can be absorbed into the descent
estimate using \eqref{eq:pl-smooth-step}, whose upper
bound is independent of $\delta_k$.
Furthermore, the proof applies the descent lemma to
the fixed objective $f$, so there is no accumulated
error from changing the smoothing scale.
The PL condition then yields the contraction in
\eqref{eq:pl-smooth-recursion}.

Thus, a sufficiently small constant step size and
any sequence $\delta_k\to0$ suffice for the expectation
limits in Theorem~\ref{thm:pl-smooth-last-iterate}.
For the almost-sure conclusions, however,
Corollary~\ref{cor:pl-smooth-almost-sure}
uses additional summability assumptions:
$\sum_k\delta_k^2<\infty$ gives convergence of the
objective values and gradients, whereas
$\sum_k\delta_k<\infty$ also gives finite path length
and convergence of the iterates.
\end{rem}
\section{Numerical experiments}
\label{sec:numerical-experiments}
We evaluate SMGD on synthetic objectives, AUC optimization,
and a reinforcement learning problem, using matched
evaluation or simulation budgets.
SMGD performs particularly well on the discontinuous
synthetic benchmark, achieving a lower mean final
objective gap than RQMC and Nelder--Mead.
The synthetic experiments also provide practical guidance:
they favor $m=1$ and a moderate number of sampled
coordinates, with gradual decay of the smoothing scale
for the discontinuous objective and rapid decay in
the smooth PL setting.
For AUC optimization, SMGD achieves results close to
Gaussian RQMC on Fashion-MNIST and Pima, while Sonar
shows a larger advantage for RQMC.
In the reinforcement learning example, SMGD consistently
approaches the numerical reference and achieves both
higher mean reward and lower variability across runs
than the selected online policy-gradient method.\subsection{Toy example}

We begin our numerical study by examining how the choice
of SMGD parameters depends on the regularity of the objective.
We consider two test problems: a bounded discontinuous
objective with high barriers and a smooth objective satisfying
the PL condition. For each problem, we compare batch sizes $m$,
numbers of sampled coordinates $n$, and smoothing schedules
under a fixed budget of function evaluations.
The schedules are motivated by
Corollaries~\ref{cor:smg-decreasing-parameters}
and~\ref{cor:pl-smooth-bandwidths}, which suggest gradual
decay of the smoothing scale in the discontinuous setting
and rapid geometric decay in the smooth PL setting.
We also compare SMGD with RQMC and Nelder--Mead on the
discontinuous problem.

Both test problems are defined on $\mathbb R^{50}$ and have
minimum value $f_*=0$. The first combines discontinuities
and flat regions with high barriers. Let $u=Qx$, where
$Q=\operatorname{diag}(I_{25},R_{25})$ and $R_{25}$ is a
fixed orthogonal matrix. We define
\begin{equation}
\label{eq:experiment-discontinuous-objective}
\begin{aligned}
    f_{\mathrm{disc}}(x)
    &=
    \sum_{i=1}^{50}
    \left[
        \mathbf 1_{\{u_i\geq0\}}
        +0.1\min\{(u_i+1)^2,1\}
    \right]+
    50\sum_{i=1}^{25}
        \mathbf 1_{\{-0.9\leq u_i\leq-0.6\}}.
\end{aligned}
\end{equation}
This function is globally bounded and has the unique
minimizer $x_*=-Q^{\mathsf T}\mathbf 1$.
We initialize at $X_0=0.5Q^{\mathsf T}\mathbf 1$, for which
$f_{\mathrm{disc}}(X_0)=55$.
The additional penalties introduce barriers between the
initial point and the minimizer in the first 25 coordinates,
allowing us to examine how smoothing helps the methods
move past sharp increases in the objective.
The block structure of $Q$ keeps these barriers aligned
with the coordinate axes while introducing interactions
among the remaining coordinates.

The smooth objective is
\begin{equation}
\label{eq:experiment-pl-objective}
    f_{\mathrm{PL}}(x)
    =
    \sum_{i=1}^{50}
    \left[
        \frac12x_i^2
        +0.2(1-\cos x_i)
        +0.8(\sin x_i-x_i)
    \right].
\end{equation}
It is $L$-smooth and satisfies the PL condition with
$\mu=1-\sqrt{0.68}$ and $L=1+\sqrt{0.68}$.
Its unique minimizer is $x_*=0$, and we initialize at
$X_0=2\mathbf 1$.
The trigonometric terms make the objective nonquadratic
and ensure that smoothing generally changes its gradient.
This example therefore allows us to examine the effect
of the smoothing scale in a setting covered by the
last-iterate convergence results.

For both test problems, we report mean objective gaps over
ten runs, with budgets of $300\,000$ function evaluations
for the discontinuous objective and $20\,000$ for the
smooth PL objective.
For each method, the parameters held fixed in a given
comparison are chosen based on the best-performing
configurations identified in pilot runs.

We first vary $m\in\{1,5,10,15,20\}$ and
$n\in\{1,10,20,30,40,50\}$, with each SMGD gradient
estimate requiring $2mn$ function evaluations.

\begin{figure}[!htbp]
    \centering
    \includegraphics[width=0.8\linewidth]{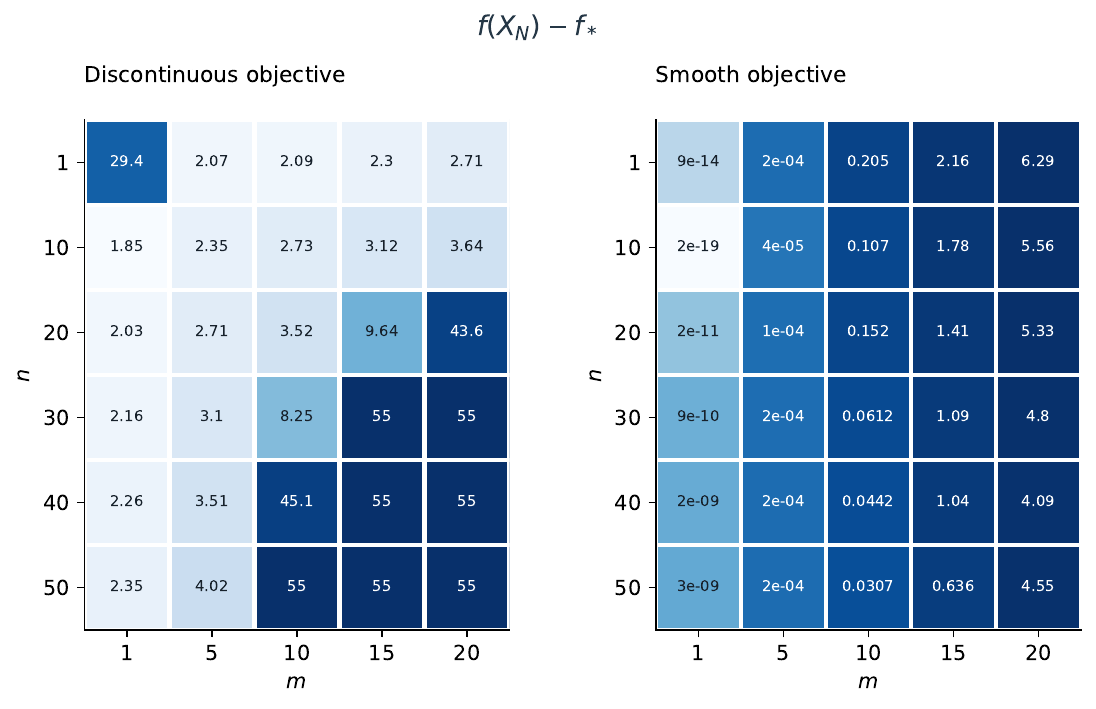}
    \caption{
        Mean objective gap $f(X_N)-f_*$ over ten runs
        for batch sizes $m\in\{1,5,10,15,20\}$ and numbers
        of sampled coordinates $n\in\{1,10,20,30,40,50\}$.
        Left: the discontinuous objective
        \eqref{eq:experiment-discontinuous-objective},
        with a budget of $300\,000$ function evaluations,
        $\delta_k=2(k+1)^{-0.08}$, and
        $\gamma_k=0.005(k+1)^{-0.4}$.
        Right: the smooth PL objective
        \eqref{eq:experiment-pl-objective},
        with a budget of $20\,000$ function evaluations,
        initial smoothing scale $\delta_0=0.8$, and
        step size $\gamma=0.035$.
    }
    \label{fig:smg-mn-heatmaps}
\end{figure}

Figure~\ref{fig:smg-mn-heatmaps} shows that the smallest
mean final objective gap on the tested grid is attained
at $(m,n)=(1,10)$ for both objectives.
Larger batches generally give worse results under the
fixed evaluation budget, suggesting that the reduction
in sampling variance does not compensate for the smaller
number of updates.
For the discontinuous objective, sampling too few
coordinates is also detrimental: with $m=1$, increasing
$n$ from $1$ to $10$ reduces the mean final gap from
$29.4$ to $1.85$, while further increases bring no improvement.
For the smooth PL objective, all configurations with
$m=1$ achieve very small gaps, whereas larger batches
leave substantially larger residuals.
These observations support using $m=1$ and a moderate
number of sampled coordinates for the subsequent experiments.

\FloatBarrier

Next, we fix $(m,n)=(1,10)$ and compare smoothing schedules:
constant scales, polynomial decay
$\delta_k=\delta_0(k+1)^{-0.08}$, and geometric decay
$\delta_k=\delta_0(0.98)^{k/2}$.
We use $\delta_0=2$ and $\gamma_k=0.005(k+1)^{-0.4}$
for the discontinuous objective, and $\delta_0=0.8$
and constant $\gamma=0.035$ for the smooth PL objective.

\begin{figure}[!htbp]
    \centering
    \includegraphics[width=0.8\linewidth]{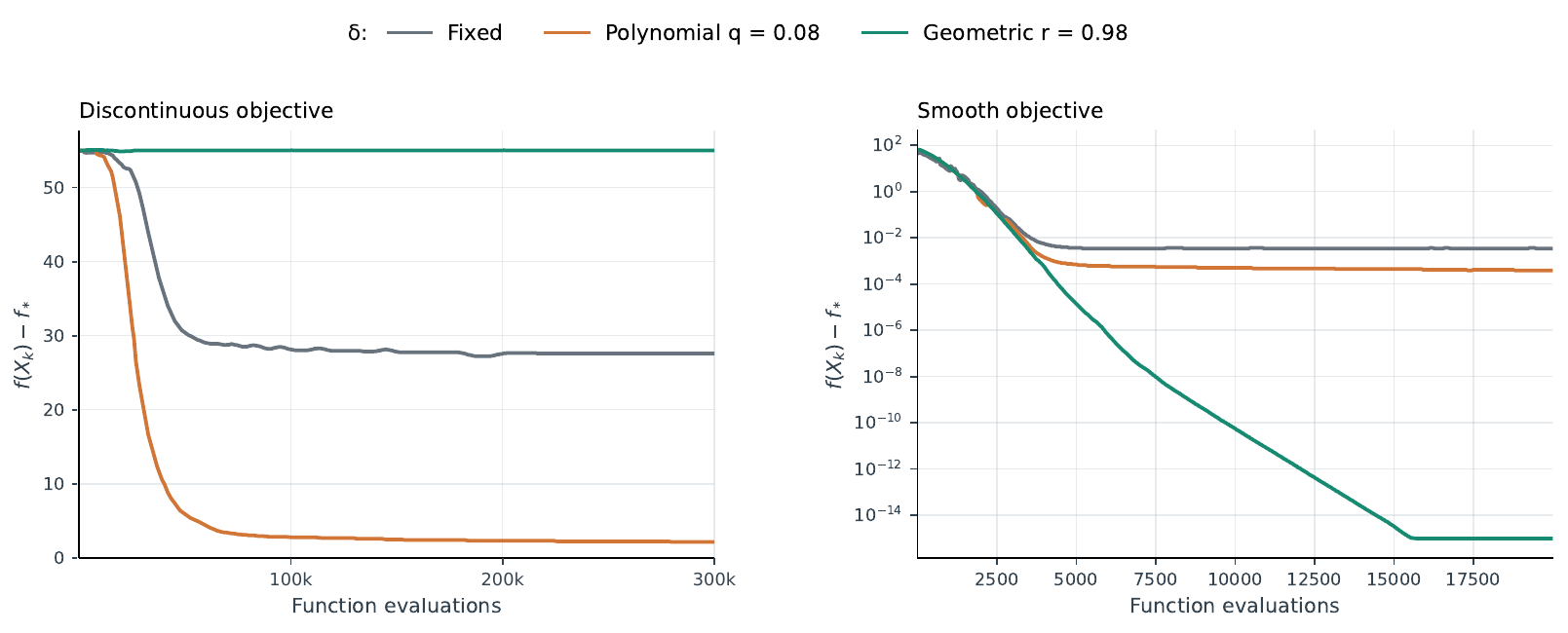}
    \caption{
        Mean objective gap $f(X_k)-f_*$ over ten runs,
        plotted against the number of function evaluations
        for three smoothing schedules:
        fixed, $\delta_k=\delta_0$;
        polynomial, $\delta_k=\delta_0(k+1)^{-0.08}$;
        and geometric, $\delta_k=\delta_0(0.98)^{k/2}$.
        Both panels use $(m,n)=(1,10)$.
        Left: the discontinuous objective
        \eqref{eq:experiment-discontinuous-objective},
        with $\delta_0=2$,
        $\gamma_k=0.005(k+1)^{-0.4}$,
        and a budget of $300\,000$ function evaluations.
        Right: the smooth PL objective
        \eqref{eq:experiment-pl-objective},
        with $\delta_0=0.8$, constant step size
        $\gamma=0.035$, and a budget of
        $20\,000$ function evaluations.
    }
    \label{fig:smg-bandwidth-schedules}
\end{figure}

Figure~\ref{fig:smg-bandwidth-schedules} shows that the
effect of the smoothing schedule differs markedly between
the two objectives.
For the discontinuous problem, polynomial decay gives
the smallest objective gap within the available budget.
A constant scale leads to a substantially higher plateau,
while geometric decay leaves the objective value close
to its initial level.
For the smooth PL objective, geometric decay produces
a much faster reduction in the gap, bringing it close
to zero, whereas the constant and polynomial schedules
leave larger residuals.
These observations support gradual reduction of the
smoothing scale for the discontinuous problem and rapid
decay in the smooth PL setting, consistent with the
schedule choices in
Corollaries~\ref{cor:smg-decreasing-parameters}
and~\ref{cor:pl-smooth-bandwidths}.

\FloatBarrier

Finally, on the discontinuous problem, we compare SMGD
with the RQMC implementation of
\citet{andrieu2024gradient} and Nelder--Mead
\citep{neldermead1965}, under the same evaluation budget.
RQMC uses $128$ Sobol points per update and sampling
variance $v_k=(k+1)^{-1}$.
Nelder--Mead uses adaptive parameters and an initial
simplex scale of $\sqrt{50}/2$, with restarts after
at most $10\,000$ evaluations from random perturbations
of the best point found so far.
The perturbations have standard deviation $0.5$.

\begin{figure}[!htbp]
    \centering
    \includegraphics[width=0.8\linewidth]{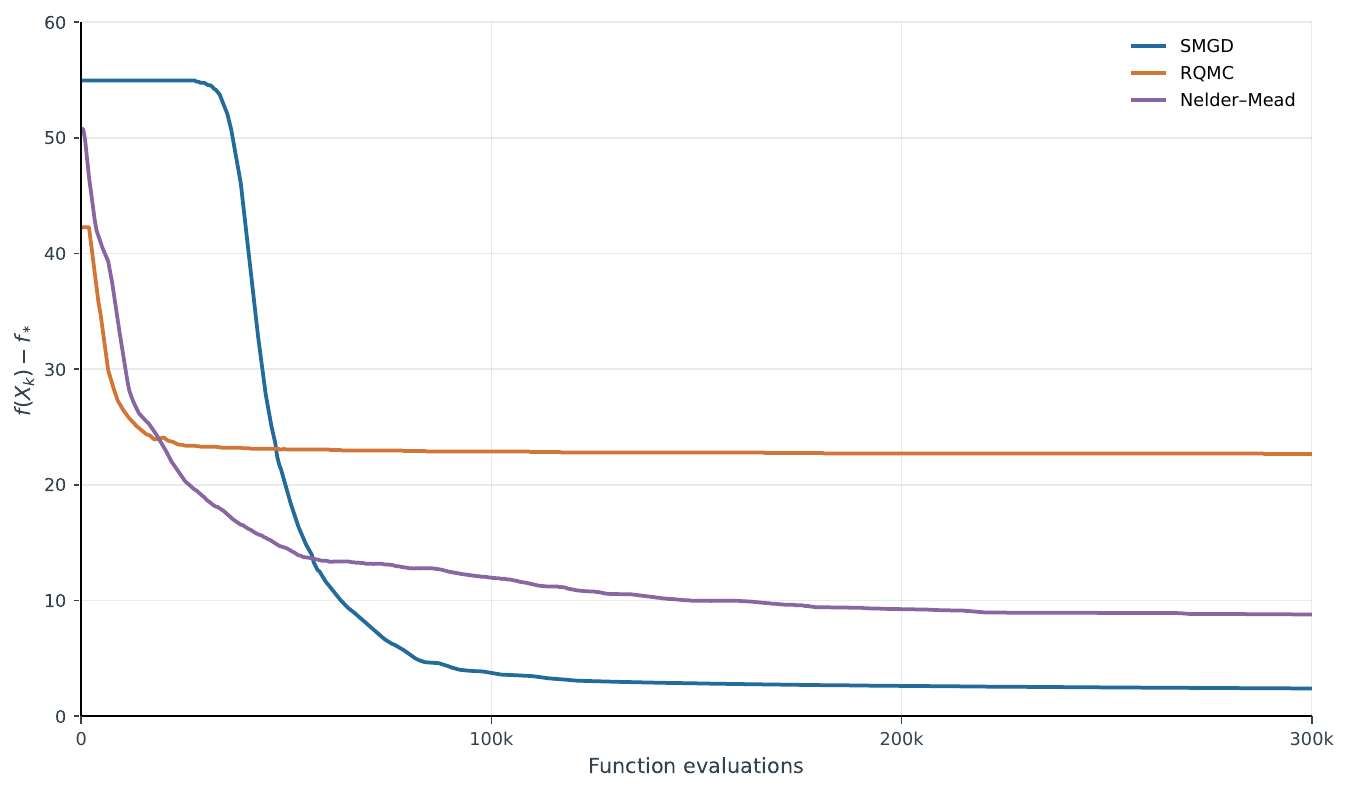}
    \caption{
        Comparison of SMGD, RQMC, and Nelder--Mead on the
        discontinuous objective
        \eqref{eq:experiment-discontinuous-objective}.
        Curves show the mean objective gap $f(X_k)-f_*$
        over ten runs, plotted against the number of
        function evaluations, with a budget of
        $300\,000$ evaluations per run.
        SMGD uses $(m,n)=(1,10)$,
        $\delta_k=2(k+1)^{-0.08}$, and
        $\gamma_k=0.005(k+1)^{-0.4}$.
        RQMC uses $128$ Sobol points per update and
        variance $v_k=(k+1)^{-1}$.
        Adaptive Nelder--Mead uses an initial simplex
        scale of $\sqrt{50}/2$ and restarts after at most
        $10\,000$ function evaluations.
        Each restart is initialized by perturbing the
        best point found so far with noise of standard
        deviation $0.5$.
    }
    \label{fig:smg-methods-comparison}
\end{figure}

Figure~\ref{fig:smg-methods-comparison} shows that SMGD
achieves the smallest mean final objective gap under the
common evaluation budget.
Although RQMC and Nelder--Mead reduce the objective more
rapidly at the start, SMGD subsequently overtakes both
methods and continues to improve.
RQMC reaches a plateau, while Nelder--Mead makes slower
progress throughout the remaining evaluations.
At the end of the budget, the mean objective gap is
approximately $2$ for SMGD, compared with $7$ for
Nelder--Mead and $22.5$ for RQMC.
This comparison illustrates the effectiveness of SMGD
on the discontinuous test problem.

\FloatBarrier
\subsection{AUC optimization on classification data}
\label{sec:numerical-auc}

We next compare SMGD with Gaussian RQMC on three
classification datasets: Pima, Sonar, and Fashion-MNIST,
following the AUC optimization examples of
\citet{andrieu2024gradient,andrieu2025convergence}.
For a scoring function $s_\theta$, the empirical AUC
measures how often positive observations receive higher
scores than negative observations.
Given $n_+$ positive observations $x_i^+$ and $n_-$
negative observations $x_j^-$, we minimize
\begin{equation}
\label{eq:experiment-auc-risk}
\begin{aligned}
    \widehat R_{\mathrm{AUC}}(\theta)
    &:=1-\widehat{\mathrm{AUC}}(\theta)=
    \frac{1}{n_+n_-}
    \sum_{i=1}^{n_+}\sum_{j=1}^{n_-}
    \left[
        \mathbf 1_{\{s_\theta(x_i^+)<s_\theta(x_j^-)\}}
        +\frac12
        \mathbf 1_{\{s_\theta(x_i^+)=s_\theta(x_j^-)\}}
    \right].
\end{aligned}
\end{equation}
This objective is bounded and depends only on pairwise
score comparisons, giving flat regions separated by
discontinuities.
The experiments therefore assess SMGD on discontinuous
objectives arising in statistical learning.
We report AUC values throughout, so larger values
indicate better ranking performance.

We use the complete Pima and Sonar datasets, containing
768 observations with eight predictors and 208 observations
with 60 predictors, respectively.
Each predictor is standardized to empirical mean zero
and variance one.
All function evaluations use the full dataset, and we
report the best empirical AUC among the queried parameters.

For Fashion-MNIST, T-shirt/top is the positive class
and the remaining classes are negative.
We randomly split the data into 63,000 training and
7,000 test images and use a linear score with a unit-norm
coefficient vector, represented by 783 stereographic
coordinates.
At each update, the training objective is estimated using
1,000 sampled positive--negative pairs, shared across
all candidate evaluations.
We report the exact test AUC of the terminal parameter,
with tuning performed using validation data from the
training partition.
Thus, Fashion-MNIST measures predictive performance on
held-out data, while Pima and Sonar assess optimization
of the full-data empirical objective.

For SMGD, we set $m=1$ and use
$\gamma_k=\gamma_0(k+1)^{-1/2}$ and
$\delta_k=\delta_0(k+1)^{-0.1}$.
The selected configurations $(n,\gamma_0,\delta_0)$ are
$(5,0.4,1)$ for Fashion-MNIST,
$(4,0.6,0.5)$ for Pima, and $(10,0.8,0.5)$ for Sonar,
with the latter two selected through pilot runs.
Gaussian RQMC uses 1,024 scrambled Sobol points per update
for Fashion-MNIST and 128 for Pima and Sonar.
Its Gaussian covariance is $0.2(k+1)^{-0.2}I$ for
Fashion-MNIST and $(k+1)^{-0.4}I$ for the other two datasets.
The Fashion-MNIST update additionally uses a step size
of $0.2(k+1)^{-1/2}$.
In all three experiments, the log weights are rescaled
to unit standard deviation.
Within each dataset, both methods receive the same budget:
$1\,024\,000$ oracle evaluations for Fashion-MNIST,
$12\,800$ for Pima, and $512\,000$ for Sonar,
including the initial evaluation in the latter two cases.
\begin{table}[!htbp]
    \centering
    \caption{
        Mean AUC $\pm$ sample standard deviation, with
        the number of runs in parentheses.
        Fashion-MNIST reports test AUC of the terminal
        parameter; Pima and Sonar report the best
        full-data empirical AUC among the queried parameters.
    }
    \label{tab:auc-three-examples}
    \small
    \begin{tabular}{lcc}
        \hline
        Dataset & SMGD &  RQMC \\
        \hline
        Fashion-MNIST
        & $0.975\pm3.16\times10^{-4}$ (3)
        & $0.978\pm6.66\times10^{-5}$ (10) \\
        Pima
        & $0.840\pm1.01\times10^{-4}$ (5)
        & $0.840\pm6.82\times10^{-5}$ (5) \\
        Sonar
        & $0.979\pm1.37\times10^{-3}$ (5)
        & $0.997\pm5.09\times10^{-5}$ (5) \\
        \hline
    \end{tabular}
\end{table}
Table~\ref{tab:auc-three-examples} shows that  RQMC
achieves higher mean AUC on all three datasets.
The differences are small in absolute AUC terms for
Fashion-MNIST and Pima, at $0.00309$ and $0.000245$,
respectively.
The advantage is more pronounced on Sonar, where
Gaussian RQMC reaches a mean empirical AUC of $0.997$,
compared with $0.979$ for SMGD.
Under the matched evaluation budgets, SMGD therefore
approaches the RQMC results on the first two problems,
while RQMC performs better on the Sonar optimization task.
\subsection{Reinforcement learning example}
\label{sec:numerical-rl}
Our final experiment concerns the three-class call-admission
problem of \citet[Section~5.3]{baxter2001experiments}.
The system has capacity 10 and 286 states, determined by
the number of active calls in each class.
The class arrival rates are $(1.8,1.6,1.4)$, the per-call
departure rates are $(0.6,0.5,0.4)$, and accepted calls
earn rewards $(1,2,4)$.
At occupancy $b$, a feasible class-$r$ arrival is accepted
with probability $\sigma(1.5(\theta_r-b))$, where
$\sigma(z)=(1+e^{-z})^{-1}$.
All runs start from $\theta=(8,8,8)$.
We maximize the stationary average reward per transition,
\begin{equation}
\label{eq:experiment-rl-objective}
    J(\theta)
    =
    \sum_s \nu_\theta(s)r_\theta(s),
\end{equation}
where $\nu_\theta$ is the stationary distribution of the
simulated Markov chain and $r_\theta(s)$ is its expected
one-step reward.

We apply SMGD to $-J(\theta)$ with $n=d=3$, $m=1$,
$\delta=2.4$, and $\gamma_k=64(k+1)^{-1/2}$.
Each update uses six simulated rollouts with horizon
$H=256$, starting from the empty system and sharing
random numbers within each reflected pair.
We compare SMGD with an online GPOMDP-based policy-gradient
method \citep{baxter2001infinite,baxter2001experiments},
with eligibility-trace parameter $\lambda=0.95$ and
step size $\gamma_t=0.3(t+1)^{-1/2}$.
The configurations are fixed after tuning on ten runs
and evaluated on 100 independent runs.
Each method receives approximately one million simulated
transitions per run, counting all rollout transitions,
including burn-in.

For evaluation, we compute the exact stationary reward
of the current policy.
Multistart optimization of this exact objective gives
the numerical reference $0.8$ within the
three-parameter policy class.
Training uses finite simulated rollouts, so this
experiment explores an application beyond the exact
function evaluations assumed in our convergence results.

\begin{figure}[!htbp]
    \centering
    \includegraphics[width=0.8\linewidth]{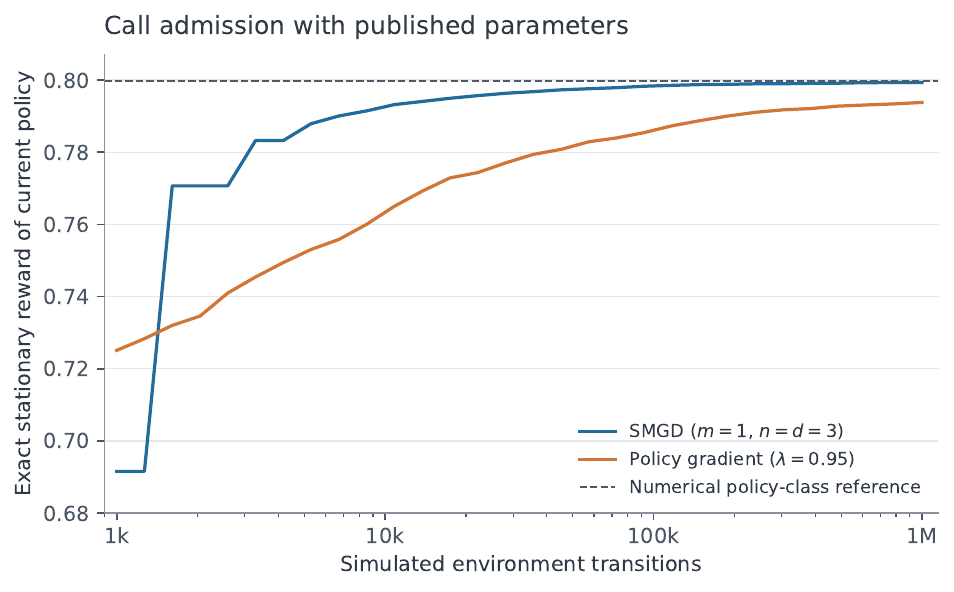}
    \caption{
        Mean stationary reward of the current policy
        over 100 runs, plotted against the number of
        simulated transitions.
        The comparison uses SMGD and online GPOMDP-based
        policy gradient.
        Rewards are computed exactly for evaluation only.
        The dashed line marks the numerical reference
        $0.8$ within the chosen policy class.
    }
    \label{fig:numerical-rl}
\end{figure}

Figure~\ref{fig:numerical-rl} compares the performance
of the two methods under the common simulation budget.
SMGD attains a mean final stationary reward of $0.799$,
with standard deviation $0.0002$, compared with
$0.794$ and $0.004$, respectively, for policy gradient.
It also achieves at least $99\%$ of the improvement
from the initial policy to the numerical reference
in 98 of the 100 runs.
Thus, SMGD obtains higher final rewards and lower
variability across runs than the selected online
policy-gradient configuration.

\section*{Statements and Declarations}

\noindent\textbf{Funding.}
BM's work on this publication was carried out as part of the
project ``Center for Trustworthy Artificial Intelligence
for Life Sciences'' (TRAILS), implemented under the
International Research Agendas programme of the Foundation
for Polish Science, co-financed by the European Union under
the European Funds for Smart Economy 2021--2027 (FENG).
KZ acknowledges support from the National Science Centre,
Poland, under the OPUS grant No.~2024/55/B/ST6/01694.

\smallskip
\noindent\textbf{Competing interests.}
The authors declare no competing interests.

\smallskip
\noindent\textbf{Author contributions.}
Both authors contributed equally to this work.

\smallskip
\noindent\textbf{Data availability.}
The Fashion-MNIST, Pima, and Sonar datasets used in this
study are publicly available. Links to their original
sources are provided in the GitHub repository listed below.
The synthetic objectives and the call-admission model
are specified in the article, and the corresponding code
is available on GitHub.

\smallskip
\noindent\textbf{Code availability.}
The code used in the numerical experiments is available at
\url{https://github.com/miasojedow/Stochastic-Molified-Gradient-Descent.git}.

\smallskip
\noindent\textbf{AI Use Declaration.}
The main ideas underlying this work were developed by the
authors. ChatGPT (OpenAI, GPT-6 Astra Pro) was used to assist
with code development, manuscript editing, and technical
steps in the proofs involving the calculation of explicit
constants. The authors reviewed and verified the AI-assisted
material and take full responsibility for the correctness
of the code, calculations, mathematical arguments, and the
final manuscript.
\bibliographystyle{plainnat}
\bibliography{references}

\begin{thebibliography}{25}
\providecommand{\natexlab}[1]{#1}
\providecommand{\url}[1]{\texttt{#1}}
\expandafter\ifx\csname urlstyle\endcsname\relax
  \providecommand{\doi}[1]{doi: #1}\else
  \providecommand{\doi}{doi: \begingroup \urlstyle{rm}\Url}\fi

\bibitem[Ajalloeian and Stich(2020)]{ajalloeian2020biased}
Ahmad Ajalloeian and Sebastian~U. Stich.
\newblock On the convergence of {SGD} with biased gradients, 2020.
\newblock ICML 2020 Workshop on Beyond First Order Methods in ML Systems; revised version, May 2021.

\bibitem[Andrieu et~al.(2024)Andrieu, Chopin, Fincato, and Gerber]{andrieu2024gradient}
Christophe Andrieu, Nicolas Chopin, Ettore Fincato, and Mathieu Gerber.
\newblock Gradient-free optimization via integration.
\newblock \emph{arXiv preprint arXiv:2408.00888}, 2024.
\newblock \doi{10.48550/arXiv.2408.00888}.

\bibitem[Andrieu et~al.(2025)Andrieu, Chopin, Fincato, and Gerber]{andrieu2025convergence}
Christophe Andrieu, Nicolas Chopin, Ettore Fincato, and Mathieu Gerber.
\newblock Convergence of a class of gradient-free optimisation schemes when the objective function is noisy, irregular, or both.
\newblock \emph{arXiv preprint arXiv:2512.03225}, 2025.
\newblock \doi{10.48550/arXiv.2512.03225}.

\bibitem[Baxter and Bartlett(2001)]{baxter2001infinite}
Jonathan Baxter and Peter~L. Bartlett.
\newblock Infinite-horizon policy-gradient estimation.
\newblock \emph{Journal of Artificial Intelligence Research}, 15:\penalty0 319--350, 2001.
\newblock \doi{10.1613/jair.806}.
\newblock URL \url{https://www.cs.cmu.edu/afs/cs/project/jair/pub/volume15/baxter01a.pdf}.

\bibitem[Baxter et~al.(2001)Baxter, Bartlett, and Weaver]{baxter2001experiments}
Jonathan Baxter, Peter~L. Bartlett, and Lex Weaver.
\newblock Experiments with infinite-horizon, policy-gradient estimation.
\newblock \emph{Journal of Artificial Intelligence Research}, 15:\penalty0 351--381, 2001.
\newblock \doi{10.1613/jair.807}.
\newblock URL \url{https://www.cs.cmu.edu/afs/cs/project/jair/pub/volume15/baxter01b.pdf}.

\bibitem[Duchi et~al.(2012)Duchi, Bartlett, and Wainwright]{duchi2012randomized}
John~C. Duchi, Peter~L. Bartlett, and Martin~J. Wainwright.
\newblock Randomized smoothing for stochastic optimization.
\newblock \emph{SIAM Journal on Optimization}, 22\penalty0 (2):\penalty0 674--701, 2012.
\newblock \doi{10.1137/110831659}.

\bibitem[Duchi et~al.(2015)Duchi, Jordan, Wainwright, and Wibisono]{duchi2015optimal}
John~C. Duchi, Michael~I. Jordan, Martin~J. Wainwright, and Andre Wibisono.
\newblock Optimal rates for zero-order convex optimization: The power of two function evaluations.
\newblock \emph{IEEE Transactions on Information Theory}, 61\penalty0 (5):\penalty0 2788--2806, 2015.
\newblock \doi{10.1109/TIT.2015.2409256}.

\bibitem[Ermoliev and Norkin(1997)]{ermoliev1997nonsmooth}
Yuri~M. Ermoliev and Vladimir~I. Norkin.
\newblock On nonsmooth and discontinuous problems of stochastic systems optimization.
\newblock \emph{European Journal of Operational Research}, 101\penalty0 (2):\penalty0 230--244, 1997.
\newblock \doi{10.1016/S0377-2217(96)00395-5}.

\bibitem[Ermoliev et~al.(1995)Ermoliev, Norkin, and Wets]{ermoliev1995mollifier}
Yuri~M. Ermoliev, Vladimir~I. Norkin, and Roger J.-B. Wets.
\newblock The minimization of semicontinuous functions: Mollifier subgradients.
\newblock \emph{SIAM Journal on Control and Optimization}, 33\penalty0 (1):\penalty0 149--167, 1995.
\newblock \doi{10.1137/S0363012992238369}.

\bibitem[Flaxman et~al.(2005)Flaxman, Kalai, and McMahan]{flaxman2005bandit}
Abraham~D. Flaxman, Adam~Tauman Kalai, and H.~Brendan McMahan.
\newblock Online convex optimization in the bandit setting: Gradient descent without a gradient.
\newblock In \emph{Proceedings of the Sixteenth Annual ACM-SIAM Symposium on Discrete Algorithms (SODA)}, pages 385--394, 2005.

\bibitem[Ghadimi and Lan(2013)]{ghadimi2013stochastic}
Saeed Ghadimi and Guanghui Lan.
\newblock Stochastic first- and zeroth-order methods for nonconvex stochastic programming.
\newblock \emph{SIAM Journal on Optimization}, 23\penalty0 (4):\penalty0 2341--2368, 2013.
\newblock \doi{10.1137/120880811}.

\bibitem[Gupal and Norkin(1977)]{gupal1977discontinuous}
A.~M. Gupal and V.~I. Norkin.
\newblock Algorithm for the minimization of discontinuous functions.
\newblock \emph{Cybernetics}, 13\penalty0 (2):\penalty0 220--223, 1977.
\newblock \doi{10.1007/BF01073313}.

\bibitem[Karimi et~al.(2019)Karimi, Miasojedow, Moulines, and Wai]{karimi2019biased}
Belhal Karimi, B{\l}a{\.{z}}ej Miasojedow, {\'{E}}ric Moulines, and Hoi-To Wai.
\newblock Non-asymptotic analysis of biased stochastic approximation scheme.
\newblock In Alina Beygelzimer and Daniel Hsu, editors, \emph{Proceedings of the Thirty-Second Conference on Learning Theory}, volume~99 of \emph{Proceedings of Machine Learning Research}, pages 1944--1974. PMLR, 2019.
\newblock URL \url{https://proceedings.mlr.press/v99/karimi19a.html}.

\bibitem[Karimi et~al.(2016)Karimi, Nutini, and Schmidt]{karimi2016linear}
Hamed Karimi, Julie Nutini, and Mark Schmidt.
\newblock Linear convergence of gradient and proximal-gradient methods under the {Polyak--{\L}ojasiewicz} condition.
\newblock In Paolo Frasconi, Niels Landwehr, Giuseppe Manco, and Jilles Vreeken, editors, \emph{Machine Learning and Knowledge Discovery in Databases}, volume 9851 of \emph{Lecture Notes in Computer Science}, pages 795--811. Springer, 2016.
\newblock \doi{10.1007/978-3-319-46128-1_50}.

\bibitem[Kiefer and Wolfowitz(1952)]{kiefer1952stochastic}
J.~Kiefer and J.~Wolfowitz.
\newblock Stochastic estimation of the maximum of a regression function.
\newblock \emph{The Annals of Mathematical Statistics}, 23\penalty0 (3):\penalty0 462--466, 1952.
\newblock \doi{10.1214/aoms/1177729392}.

\bibitem[Kornowski and Shamir(2024)]{kornowski2024optimal}
Guy Kornowski and Ohad Shamir.
\newblock An algorithm with optimal dimension-dependence for zero-order nonsmooth nonconvex stochastic optimization.
\newblock \emph{Journal of Machine Learning Research}, 25\penalty0 (122):\penalty0 1--14, 2024.
\newblock URL \url{https://jmlr.org/papers/v25/23-1159.html}.

\bibitem[Kozak et~al.(2023)Kozak, Molinari, Rosasco, Tenorio, and Villa]{kozak2023zeroth}
David Kozak, Cesare Molinari, Lorenzo Rosasco, Luis Tenorio, and Silvia Villa.
\newblock Zeroth-order optimization with orthogonal random directions.
\newblock \emph{Mathematical Programming}, 199:\penalty0 1179--1219, 2023.
\newblock \doi{10.1007/s10107-022-01866-9}.

\bibitem[Kreimer and Rubinstein(1992)]{kreimer1992nondifferentiable}
Joseph Kreimer and Reuven~Y. Rubinstein.
\newblock Nondifferentiable optimization via smooth approximation: General analytical approach.
\newblock \emph{Annals of Operations Research}, 39\penalty0 (1):\penalty0 97--119, 1992.
\newblock \doi{10.1007/BF02060937}.

\bibitem[Lin et~al.(2022)Lin, Zheng, and Jordan]{lin2022gradientfree}
Tianyi Lin, Zeyu Zheng, and Michael~I. Jordan.
\newblock Gradient-free methods for deterministic and stochastic nonsmooth nonconvex optimization.
\newblock In \emph{Advances in Neural Information Processing Systems}, volume~35, pages 26160--26175, 2022.
\newblock URL \url{https://papers.neurips.cc/paper_files/paper/2022/hash/a78f142aec481e68c75276756e0a0d91-Abstract-Conference.html}.

\bibitem[Nelder and Mead(1965)]{neldermead1965}
John~A. Nelder and Roger Mead.
\newblock A simplex method for function minimization.
\newblock \emph{The Computer Journal}, 7\penalty0 (4):\penalty0 308--313, 1965.
\newblock \doi{10.1093/comjnl/7.4.308}.

\bibitem[Nesterov(2004)]{nesterov2004introductory}
Yurii Nesterov.
\newblock \emph{Introductory Lectures on Convex Optimization: A Basic Course}, volume~87 of \emph{Applied Optimization}.
\newblock Kluwer Academic Publishers, 2004.
\newblock \doi{10.1007/978-1-4419-8853-9}.

\bibitem[Nesterov and Spokoiny(2017)]{nesterov2017random}
Yurii Nesterov and Vladimir Spokoiny.
\newblock Random gradient-free minimization of convex functions.
\newblock \emph{Foundations of Computational Mathematics}, 17\penalty0 (2):\penalty0 527--566, 2017.
\newblock \doi{10.1007/s10208-015-9296-2}.

\bibitem[Pflug(1989)]{pflug1989sampling}
Georg~Ch. Pflug.
\newblock Sampling derivatives of probabilities.
\newblock \emph{Computing}, 42\penalty0 (4):\penalty0 315--328, 1989.
\newblock \doi{10.1007/BF02243227}.

\bibitem[Rando et~al.(2023)Rando, Molinari, Rosasco, and Villa]{rando2023optimal}
Marco Rando, Cesare Molinari, Lorenzo Rosasco, and Silvia Villa.
\newblock An optimal structured zeroth-order algorithm for non-smooth optimization.
\newblock In \emph{Advances in Neural Information Processing Systems}, volume~36, pages 36738--36767, 2023.
\newblock URL \url{https://papers.neurips.cc/paper_files/paper/2023/hash/7429f4c1b267cf619f28c4d4f1532f99-Abstract-Conference.html}.

\bibitem[Spall(1992)]{spall1992multivariate}
James~C. Spall.
\newblock Multivariate stochastic approximation using a simultaneous perturbation gradient approximation.
\newblock \emph{IEEE Transactions on Automatic Control}, 37\penalty0 (3):\penalty0 332--341, 1992.
\newblock \doi{10.1109/9.119632}.

\end{thebibliography}

\end{document}